\documentclass[12pt]{amsart}
\usepackage{graphicx}

\usepackage{xr-hyper}
\usepackage{hyperref, cleveref}
\usepackage[usenames,dvipsnames]{xcolor}
\hypersetup{
	colorlinks=true,
	linkcolor=blue,
	filecolor=blue,      
	urlcolor=cyan,
	citecolor=magenta}
\usepackage{latexsym,amsmath,amssymb,amsfonts,amscd,graphics,appendix,amsxtra}
\usepackage[mathscr]{eucal}
\usepackage[all]{xypic}
\usepackage[normalem]{ulem}
\usepackage{fullpage}
\usepackage{longtable, booktabs}
\usepackage{tikz-cd}
\usepackage{enumitem}

\newcommand{\theoremref}[1]{\hyperref[#1]{Theorem~\ref*{#1}}}
\newcommand{\claimref}[1]{\hyperref[#1]{Claim~\ref*{#1}}}
\newcommand{\situationref}[1]{\hyperref[#1]{Situation~\ref*{#1}}}
\newcommand{\lemmaref}[1]{\hyperref[#1]{Lemma~\ref*{#1}}}
\newcommand{\definitionref}[1]{\hyperref[#1]{Definition~\ref*{#1}}}
\newcommand{\propositionref}[1]{\hyperref[#1]{Proposition~\ref*{#1}}}
\newcommand{\conjectureref}[1]{\hyperref[#1]{Conjecture~\ref*{#1}}}
\newcommand{\corollaryref}[1]{\hyperref[#1]{Corollary~\ref*{#1}}}
\newcommand{\exerciseref}[1]{\hyperref[#1]{Exercise~\ref*{#1}}}

\numberwithin{equation}{section}
\theoremstyle{plain}
\newtheorem{theorem}[equation]{Theorem}

\newtheorem{lemma}[equation]{Lemma}

\newtheorem{proposition}[equation]{Proposition}
\newtheorem{corollary}[equation]{Corollary}

\theoremstyle{remark}
\newtheorem{remark}[equation]{Remark}

\theoremstyle{definition}

\newtheorem{definition}[equation]{Definition}

\newtheorem{example}[equation]{Example}

\def\Q{\mathbb{Q}}

\def\Pic{\operatorname{Pic}}

\def\Tr{\operatorname{Tr}}
\def\Sym{\operatorname{Sym}}

\DeclareMathOperator{\im}{Im}

\newcommand{\bP}{\mathbb{P}}

\newcommand{\bZ}{\mathbb{Z}}
\newcommand{\bQ}{\mathbb{Q}}
\newcommand{\bR}{\mathbb{R}}
\newcommand{\bC}{\mathbb{C}}

\newcommand{\Aut}{\mathrm{Aut}}
\newcommand{\Bir}{\mathrm{Bir}}

\newcommand{\Proj}{\mathrm{Proj}}
\newcommand{\Sing}{\mathrm{Sing}}

\newcommand{\rank}{\mathrm{rank}}

\newcommand{\id}{\mathrm{id}}

\newcommand{\codim}{\mathrm{codim}}

\newcommand{\Prym}{\mathrm{Prym}}

\newcommand{\NS}{\mathrm{NS}}

\newcommand{\PGL}{\mathrm{PGL}}

\newcommand{\Mon}{\mathrm{Mon}}

\newcommand{\calA}{\mathcal{A}}

\newcommand{\calO}{\mathcal{O}}
\newcommand{\calP}{\mathcal{P}}

\newcommand{\calE}{\mathcal{E}}

\newcommand{\calK}{\mathcal{K}}
\newcommand{\calB}{\mathcal{B}}
\newcommand{\calI}{\mathcal{I}}
\newcommand{\calM}{\mathcal{M}}

\newcommand{\calC}{\mathcal{C}}

\newcommand{\calY}{\mathcal{Y}}

\newcommand{\calU}{\mathcal{U}}
\newcommand{\calW}{\mathcal{W}}

\newcommand{\fg}{\mathfrak{g}}

\newcommand{\fgl}{\mathfrak{gl}}
\newcommand{\fsl}{\mathfrak{sl}}
\newcommand{\fso}{\mathfrak{so}}

\newcommand{\calZ}{\mathcal{Z}}

\newcommand{\Amp}{\mathrm{Amp}}

\newcommand{\Def}{\mathrm{Def}}

\newcommand{\Fix}{\mathrm{Fix}}
\newcommand{\markman}{\calW^{pex}}
\newcommand{\mongardi}{\calW}
\newcommand{\Nef}{\mathrm{Nef}}

\newcommand{\OG}{\Lambda}
\newcommand{\cubic}{\mathbf{L}}

\author{Lisa Marquand}
\address{Department of Mathematics, Rutgers University - New Brunswick,
	Hill Center,
	110 Frelinghuysen Road,
	Piscataway,
	NJ 08854}
\email{lisa.marquand@rutgers.edu}

\begin{document}
	
	\title[]{Nikulin type symplectic involutions of $OG10$ type manifolds}
	\begin{abstract} 
		A birational symplectic involution $\iota$ of a hyperk\"ahler manifold $Z$ of $OG10$ type is of Nikulin type if $H^2(Z,\bZ)_{\iota}\cong E_8(-2)$. We study the geometry of both the fixed loci and the birational quotient of $Z$ for such an involution. We show that one can replace $Z$ with a suitable singular model on which the involution acts regularly. More generally, we construct such a contraction for a finite group of symplectic birational transformations of a projective hyperkähler manifold with $b_2\geq 5$, provided its coinvariant lattice is spanned over $\bQ$ by wall divisors. In the Nikulin case, the fixed locus of the induced involution is the disjoint union of $119$ smooth $K3$ surfaces and a six-dimensional irreducible symplectic variety $F$ with $120$ isolated singularities locally isomorphic to $\bC^6/\{\pm1\}$.
		For involutions arising from very general cubic fourfolds with a symplectic involution via the Laza--Sacc\`a--Voisin construction, we give a geometric description of $F$ as a compactification of the dual of a relative Prym variety, and compute $b_2(F)=17$.
		Finally, we show that the quotient is a $\bQ$-factorial terminal irreducible symplectic variety, and compute its Betti numbers utilising the LLV decomposition of $Z$.
	\end{abstract}
	\date{\today}
	\bibliographystyle{amsalpha}
	\maketitle
	
	\section{Introduction}
	
	Cubic fourfolds have been intensely studied in algebraic geometry from many different points of view. 
	In particular, one can construct many examples of smooth hyperk\"ahler manifolds from their geometry, most famously the variety of lines \cite{MR818549}. There has also been renewed interest in studying the automorphism groups of cubic fourfolds \cite{LZ22}, with connections to rationality or $G$-linearisability \cite{Mar23,BvBT25,BGM26}. 
	
	These two areas come together in the search for examples of new hyperk\"ahler varieties. A cubic fourfold $X$ with a finite group $G$ of automorphisms induces interesting group actions on the associated hyperk\"ahler manifolds $Z$. When this group is in addition symplectic, i.e. acts trivially on $H^{3,1}(X)$, the induced action on $Z$ is also symplectic. In this situation, both the fixed locus and the quotient inherit an induced holomorphic symplectic form. One hopes to construct new symplectic varieties in this way. Indeed, relative Prym varieties arise as components of fixed loci of birational involutions, first studied in  \cite{MR2370223}, and further developed in \cite{MR3343832,Mat16,BCGPSV}. The fixed loci of symplectic automorphisms induced on the variety of lines have been studied by Camere \cite[\S7]{Cam12} in the case of involutions, and more
	generally by Fu \cite[\S5]{Fu16} for automorphisms of prime power order. This was expanded to the classification of fixed loci of finite order symplectic automorphisms of manifolds of $K3^{[2]}$ type in \cite[Theorem 4.9 and Table 2]{HM19}. The quotients of manifolds of $K3^{[2]}$ type by
	symplectic involutions give rise, after a partial
	resolution, to the so-called Nikulin orbifolds
	(see for instance \cite{CGKK24}).
	
	The purpose of this paper is to initiate the systematic study of fixed loci and quotients of hyperk\"ahler manifolds $Z$ of $OG10$ type. This is made difficult by the fact that such a manifold does not admit any non-trivial symplectic automorphisms of finite order \cite{GGOV24}. However, possible finite subgroups of the group of symplectic birational transformations $\Bir_S(Z)$ of $Z$ have been classified in \cite{MM25, MM25b}, with many such groups being induced from a cubic fourfold via the LSV construction \cite{LSV,Sacca}. We focus first on the case of symplectic involutions: a symplectic involution $\iota\in \Bir_S(Z)$ is said to be of \textbf{Nikulin type} if the coinvariant lattice $H^2(Z,\bZ)_\iota \cong E_8(-2)$. Our main result is the following:
	
	\begin{theorem}\label{mainthmA}
		Let $Z$ be a projective hyperk\"ahler manifold of $OG10$ type equipped with an involution of Nikulin type $\iota\in \Bir_S(Z)$. Then, after possibly replacing $Z$ by a birational hyperk\"ahler model, there exists a symplectic contraction $\varphi:Z\to \overline Z$, contracting 120 disjoint Lagrangian $\bP^5$'s to isolated points, such that the induced involution $\overline\iota$ of $\overline Z$ is regular. Further:
		\begin{enumerate}
		\item $\Fix(\overline\iota)$ consists of the disjoint union of one 6-dimensional component $F$, and 119 smooth $K3$ surfaces.
		\item $F$ is a $\bQ$-factorial terminal irreducible symplectic variety with 120 isolated singularities, each locally analytically isomorphic to $(\bC^6/\pm \id,0)$. Moreover, $b_2(F)=17$ and $\chi(F)=1992$.
		\item The quotient $Y:=\overline Z/\langle \overline \iota\rangle$ is a projective $\bQ$-factorial terminal irreducible symplectic variety, with
		$$\pi_1(Y_{reg})=\bZ/2\bZ, \qquad b_2(Y)=16, \qquad b_5(Y)=84, \qquad \chi(Y)=90576.$$
		The locally trivial deformation types of $F, Y$ are independent of the pair $(Z,\iota)$.
		\end{enumerate}
	\end{theorem}
	
	The proof of Theorem~\ref{mainthmA} relies on two
	geometric realisations of involutions of Nikulin type.
	The first arises from a moduli space of sheaves on a $K3$ surface with a symplectic involution, studied by Beckmann and Oberdieck \cite[\S7.3]{BO22}.
	The second arises from a cubic fourfold with a symplectic involution. 
	While the former allows us to determine all the components of the fixed locus, the latter allows us to study the geometry of the six-dimensional component $F$.
	
	Let $X$ be a smooth cubic fourfold with a symplectic involution $\phi\in \Aut(X)$ (see \cite{Mar23} for instance). Then $\phi$ induces an involution of Nikulin type $\iota\in\Bir_S(Z)$ on any associated LSV manifold $\pi:Z\to B\cong(\bP^5)^\vee$ \cite[Theorem~5.1]{MM25}. The involution $\iota$ preserves the Lagrangian fibration, and we can choose the contraction of Theorem \ref{mainthmA} to respect the Lagrangian fibration on $Z$. The involution acts on the base $B$, fixing two disjoint linear subspaces $B^+, B^-\subset B$ of dimension 3 and 1 respectively. The components of the fixed loci are fibered over these spaces: in particular, the component $F$ admits a Lagrangian fibration $\pi_F:F\to B^+\cong \bP^3$. The base parametrises hyperplane sections of $X$ containing a pointwise fixed line $L\subset X$; we give the following geometric description of the fibers of $\pi_F$. 
	
	\begin{theorem}\label{mainthmprym}
		Assume that $(Z,\iota)$ is an LSV manifold associated with a very general cubic fourfold $(X,\phi)$, where $\phi\in \Aut(X)$ is a symplectic involution.
		Then $F$ admits a Lagrangian fibration $\pi_F:F\to \bP^3$ whose general fiber is the dual of a Prym variety
			\[
			J(Y_b)^{\tau_b}\cong
			\operatorname{Prym}(\widetilde C_b/C_b)^\vee,
			\]
			where $\mu:\widetilde C_b\to C_b$ is a double cover of a smooth plane cubic branched at six distinct points.
			Moreover, the smooth fibers of $\pi_F$ admit a
			polarisation of type $(1,2,2)$.
		\end{theorem}
		The family of curves $C_b$ are obtained as hyperplane sections of a cubic surface $S\subset X$ that is pointwise fixed by the involution $\phi\in \Aut(X)$. The surface $S$ admits a natural $K3$ double cover - the corresponding family of Prym varieties was considered in \cite[Corollary~3.5.3]{MarThesis}, and gives rise to a special family of the relative compactified Prym varieties constructed by Matteini \cite{Mat16}.
		In \cite[\S6.2]{Saw20}, Sawon asks for a geometric description of the dual fibration of the Matteini system. Theorem~1.2 provides such a description over a dense open subset of the base for this special family.
	
	We briefly explain the strategy of the proof of Theorem \ref{mainthmA}. The first step is to construct a singular model of $Z$ on which the involution acts regularly. The construction relies on the fact that the coinvariant lattice of an involution of Nikulin type is generated by wall divisors. In fact, we prove the following more general result.
	
	\begin{theorem}[Theorem~\ref{thm: contract to regular}]
		\label{mainthm: contraction}
		Let $Z$ be a projective hyperk\"ahler manifold with
		$b_2(Z)\geq 5$, and let $G\leq\Bir_S(Z)$ be a finite group
		of symplectic birational transformations. Suppose that the
		coinvariant lattice $\Lambda_G:=H^2(Z,\bZ)_G$ is generated
		over $\bQ$ by wall divisors.
		
		Then, after possibly replacing $Z$ by a birational model,
		there exists a small symplectic contraction
		$\varphi:Z\to\overline Z$ such that
		\begin{enumerate}
			\item the induced action of $G$ on $\overline Z$ is faithful,
			regular and symplectic;
			\item under pullback, we have
			\[
			H^2(\overline Z,\bQ)=H^2(Z,\bQ)^G.
			\]
		\end{enumerate}
	\end{theorem}
	
	Note that in the case that $G$ is induced from a cubic fourfold $X$, the coinvariant lattice $\Lambda_G$ is always generated over $\bQ$ by wall divisors (see Remark \ref{rem: gen by wall}). Thus in this situation, one always obtains such a contraction.
	
	The main difficulty in studying the fixed locus $\Fix(\overline\iota)\subset \overline Z$ is that we lose control over the contraction, and thus in general do not understand the singularities of $\overline Z$ (and thus of $\Fix(\overline\iota))$. 
	For an involution of Nikulin type however, we can understand the contraction $\varphi:Z\to\overline Z$ by deforming to a contraction arising from a moduli space of sheaves on a $K3$ surface, studied by Beckmann and Oberdieck \cite[Section 7.3]{BO22}. 
	To this end, we prove the following deformation result in Section \ref{sec:deformation}, which holds more generally for finite groups of automorphisms of $\overline{Z}$.
	
	\begin{theorem}\label{mainthm: deformation}
		Let $\Phi:\calZ\to\overline{\calZ}$ be a locally trivial family of small symplectic contractions over a simply connected smooth analytic base $S$. Suppose that for some
		$0\in S$, there exists a finite group
		$G\leq\Aut(\overline Z_0)$ acting trivially on
		$H^2(\overline Z_0,\bQ)$.
		
		Then the action of $G$ extends uniquely to a fiberwise regular action on $\overline{\calZ}$ and induces a fiberwise birational action on $\calZ$. Moreover,
		\begin{enumerate}
			\item the actions of $G$ on $H^2(Z_s,\bZ)$ are
			identified via parallel transport;
			\item the family $\overline{\calZ}^G\to S$ is a
			locally trivial deformation of $\overline Z_0^G$.
		\end{enumerate}
	\end{theorem}
	The extension of the action of $G$ to $\overline{\calZ}$ follows from a recent result of Denisi and Onorati \cite[Main Theorem]{DO}. In our situation, we need to also consider the induced birational action on the resolutions. Indeed, since the representation of $\Bir(Z)$ on $H^2(Z,\bZ)$ is faithful for manifolds of $OG10$ type, this allows us to identify the birational involution obtained by deformation with our original involution $\iota$.

	When the involution is induced from a cubic fourfold, we can determine some components of $\Fix(\overline\iota)$ by studying the induced
	involutions on the intermediate Jacobians of cubic threefolds obtained as invariant hyperplane sections of $X$.
	However, it is a priori unclear whether there are additional components contained entirely over the discriminant locus.
	By deforming to the moduli space described above, we are able to determine the entire fixed locus.
	
	\begin{remark}
		For a cubic fourfold with symplectic automorphism of order $p$ which in addition does not contain planes, then it is possible to study the fixed locus on the analogous $\overline Z$ by the same method. Indeed, one wants to deform the LSV manifold $Z$ to a hyperk\"ahler $Z'$ which is the resolution of a singular $OG10$ moduli space $\calM$ of sheaves. The condition of not containing any planes ensures that the resolution $Z'\to \calM$ factors via $Z'\to \overline Z'\to \calM$, where $Z'\to \overline Z'$ is a small contraction which deforms to the original contraction. One can use the techniques of \cite{BO22} to compute the fixed loci on this model, and use Theorem \ref{mainthm: deformation} to deform the fixed locus back. Since this involves many calculations in the derived category beyond the scope of this article, we leave this to the interested reader.
			\end{remark}
	
	Finally, in Section~\ref{sec: cohomology}, we compute the Betti numbers of $\overline Z$ and its quotient $Y$. In order to do so, we study the action of the involution on $H^*(Z,\bQ)$ via the LLV decomposition of the cohomology of $Z$ \cite{GKLR22}, extending the techniques of \cite{BGGG25} to the case of birational actions.
	Interestingly, although the odd cohomology of $Z$ vanishes \cite{dCRS}, both $\overline Z$ and $Y$ have
	non-trivial odd cohomology. 
	The complete lists of Betti numbers are given in Theorems \ref{thm: Nikulin orbifold} and \ref{thm: betti numbers for barZ}.
	
	\subsection*{Acknowledgements} The author has benefitted from many illuminating mathematical conversations with Radu Laza over the years working on this project. She would like to thank Giovanni Mongardi for pointing her to the example in \cite{BO22}. She also thanks Giulia Sacc\'a for many useful suggestions in the early stages of this manuscript, and thanks Greg Pearlstein and Zheng Zhang for useful discussions regarding the LLV decomposition.
	
	\subsection*{AI disclosure}
	The main ideas, strategies and proofs of this paper were developed by the author over the course of the past few years, but with alternative (and more complicated) arguments or missing details. 
	The author streamlined many arguments over the summer of 2026 by using ChatGPT 5.6 Sol as an interactive tool for mathematical discussion, exploration of proof strategies, and locating references and refereeing earlier versions.
	Most recently, the author utilised ChatGPT Astra to audit the manuscript, where it provided suggestions to compute the Betti number of the six dimensional fixed locus component and the Betti numbers in \S \ref{sec: cohomology},  along with minor corrections throughout.
	The article is written by the author, who is responsible for its content and correctness.

	\subsection*{Notation}
	A lattice $L$ is a free finitely generated $\bZ$-module equipped with a non-degenerate symmetric integral bilinear pairing $x\cdot y\in \bZ$ for $x,y\in L$. We denote by $x^2=x\cdot x$. The lattice $L$ is even if $x^2\in 2\bZ$ for all $x\in L$. 
	We denote by $A_n, D_n, E_6, E_8$ the standard positive definite root lattices, and by $U$ the hyperbolic lattice. 
	The lattice $L(k)$ is obtained from $L$ by multiplying the pairing by $k$. 
	The lattice $\langle k\rangle$ denotes the lattice $\bZ$ with $x^2=k$ for a generator $x$.
	We denote by $L^*$ the dual lattice, and note that $L\subset L^*\subset L\otimes \bQ$. The finite abelian group $D(L):=L^*/L$ is the discriminant group with induced quadratic form $q_L:D(L)\rightarrow \bQ/2\bZ$ in the even case.
	
	\section{Preliminaries}
	
	In Section \ref{OG10}, we recall the basics of birational transformations of $OG10$ type hyperk\"ahler manifolds. In Section \ref{subsec: cones} we discuss the structure of the birational K\"ahler cone for such a manifold. Finally, in Section \ref{subsec: sing HK}, we recall the definitions of irreducible symplectic varieties, and discuss symplectic contractions.
	
	\subsection{Manifolds of $OG10$ type}\label{OG10}
	A hyperk\"ahler manifold is a simply connected, compact, K\"ahler manifold $Z$ such that $H^0(Z,\Omega_Z^2)$ is generated by a symplectic holomorphic form $\sigma$. A hyperk\"ahler manifold $Z$ is said to be of $OG10$ type if it is deformation equivalent to O'Grady's 10-dimensional exceptional example \cite{MR1703077}.
	
	Let $Z$ be a manifold of $OG10$ type. By \cite{MR2349768}, there is an isometry $(H^2(Z,\bZ),q_Z)\cong \OG,$ where  $q_Z$ denotes the Beauville-Bogomolov-Fujiki form and $$\OG:=U^3\oplus E_8(-1)^2\oplus A_2(-1).$$ 
	The choice of isometry $\eta$ as above is often called a marking. We often fix a marking $\eta:H^2(Z,\bZ)\cong \OG$. 
	
	Any birational transformation of $Z$ is well defined in codimension one, and so we obtain an isometry of the lattice $\OG$ via pullback and the marking.
	More precisely, we let 
	$$\eta_*:\Bir(Z)\rightarrow O(\Lambda), f\mapsto \eta\circ (f^{-1})^*\circ\eta^{-1}.$$
	
	\begin{lemma}\cite[Theorem 3.1]{MW17}\label{faithfulness of rep - add}
	The representation $\eta_*$ is faithful. In particular, any two birational transformations of $Z$ with the same action on $H^2(Z,\bZ)$ coincide.		
	\end{lemma}
	Further, the image of $\eta_*$ lies in the group $O^+(\Lambda)$, the group of orientation-preserving isometries \cite{OnoratiOG10}. In fact, the group of parallel transport operators $\Mon^2(Z)$ acting on $H^2(Z,\bZ)$ is isomorphic to $O^+(\Lambda)$.
	Denote by $\Mon(Z)$ the full monodromy group, acting on the full integral cohomology ring, and let \[r\colon \Mon(Z)\longrightarrow \Mon^2(Z)\] be the restriction map.
	
	\begin{proposition}\label{prop: bir on full coho}
		Suppose that $Z$ is of $OG10$ type. Then $\Mon(Z)\cong \Mon^2(Z)$, and there is a canonical group homomorphism
		\[
		\rho_Z\colon \Bir(Z)\longrightarrow
		\Aut_{\mathrm{gr\text{-}ring}}\bigl(H^*(Z,\mathbb Z)\bigr)
		\]
		whose restriction to $H^2(Z,\mathbb Z)$ is the representation $\eta_*$ of $\Bir(Z)$.
		
		In particular, every finite subgroup $G\leq\Bir(Z)$
		acts on the integral cohomology ring $H^*(Z,\mathbb Z)$,
		and this action is compatible with cup products.
	\end{proposition}
	\begin{proof}
	We first claim that $r:\Mon(Z)\to \Mon^2(Z)$ is an isomorphism. 
	By \cite[Corollary~7.3]{VerbitskyTorelli}, together with the corrections in \cite{VerbitskyErratum},
	the restriction homomorphism $r$ is injective provided that a very general deformation of $Z$
	has trivial automorphism group, which holds for manifolds of $OG10$ type. 
	Indeed, by \cite[Theorem~3.1]{MW17}, the
	natural representation \[\Aut(Z)\longrightarrow O(H^2(Z,\mathbb Z))\]
	is injective for every manifold $Z$ of $\mathrm{OG10}$-type.
	Moreover, for a very general deformation $Z$, the only integral Hodge isometries of $H^2(Z,\mathbb Z)$ are $\pm\mathrm{id}$. Since $-\mathrm{id}$ does not preserve the K\"ahler cone, we conclude that $\Aut(Z)=\{1\}$.
	
	It follows that $\Mon(Z)\cong \Mon^2(Z)$ for every manifold of $OG10$ type $Z$. We thus define
	$\rho:\Bir(Z)\to 	\Aut_{\mathrm{gr\text{-}ring}}\bigl(H^*(Z,\mathbb Z)\bigr)$ by $\rho(f)=r^{-1}\circ\eta_*(f)$. 
	This is a well defined group homorphism, and monodromy operators on $H^*(Z,\mathbb Z)$ preserve both the integral structure and the cup product. 
	Hence $\rho_Z$ takes values in the group of graded ring automorphisms, as claimed.
	\end{proof}
	
	By abuse of notation, we will often write $G$ for both the geometric action on $Z$, and for the image $\eta_*(G)\leq O(\Lambda)$. For a finite group $G\leq\Bir(Z)$, we denote by 

	$$\Lambda^G\subset \Lambda$$ the invariant sublattice, and by $$\Lambda_G:=(\Lambda^G)^\perp$$ the coinvariant sublattice.
	
		\begin{definition}
		A group $G\leq\Bir(Z)$ is said to be \textbf{symplectic} if the induced action on $H^2(Z,\bZ)$ acts trivially on the symplectic form $\sigma$. 
		We denote by $\Bir_S(Z)\leq \Bir(Z)$ the subgroup of symplectic birational transformations.
	\end{definition}
	
	Possible groups of symplectic birational transformations of $OG10$ type manifolds have been classified in \cite{MM25},\cite{MM25b}, along with the possible induced actions on $\Lambda$. Note that a manifold of $OG10$ type does not admit any nontrivial regular symplectic automorphisms of finite order by \cite{GGOV24}.
	
	\begin{definition}
		Let $Z$ be a manifold of $OG10$ type and $\iota\in \Bir_S(Z)$ a symplectic involution. We say that $\iota$ is of \textbf{Nikulin type} if the coinvariant lattice for $G=\langle \iota\rangle$ is  $\Lambda_G\cong E_8(-2)$.
	\end{definition}
	
	By \cite[Theorem~3.1]{MM25}, we can choose a marking of the lattice $\Lambda$ for which any involution of Nikulin type acts by
	\[
	(k,x,y)\longmapsto(k,y,x),\qquad
	\Lambda=(U^3\oplus A_2(-1))\oplus E_8(-1)^2.
	\]
	Further, we can choose the marking of $Z$ to preserve the orientation. Indeed, multiplication by \(-1\) on the first summand reverses the orientation of a positive three-plane and commutes with the involution. Once its action on \(H^2(Z,\bZ)\) is specified, the birational involution on \(Z\) is unique by \cite[Theorem~3.1]{MW17}.

	\subsection{Cones and wall divisors}\label{subsec: cones}
	Let $Z$ be a projective manifold of $OG10$ type. Denote by
	$\mathcal C_Z$ the component of
	$\{x\in H^{1,1}(Z,\bR):q_Z(x)>0\}$ containing the K\"ahler cone $\calK_Z$, and put
	$\mathcal P_Z=\mathcal C_Z\cap\NS(Z)_{\bR}$.
	The ample cone is the intersection $\Amp(Z):=\mathcal K_Z\cap\NS(Z)_{\bR}$ and the nef cone $\Nef(Z)$ is its closure. The birational K\"ahler cone is
	\[
	\mathcal{BK}(Z)=\bigcup_{\psi:Z\dashrightarrow Z'}\psi^*\mathcal K_{Z'},
	\]
where $Z'$ runs through the smooth irreducible holomorphic symplectic birational models. 

	\begin{theorem}\label{theorem: hodge torelli}\cite[Proposition~5.6, Corollary~5.7]{Mar11}
		\cite[Theorem~5.4]{OnoratiOG10}
		Let $Z$ be a marked manifold of $OG10$ type.
		A Hodge isometry $g\in O^+(\Lambda)$ is induced by a birational transformation $f\in \Bir(Z)$ if and only if it preserves the birational K\"ahler cone $\calB\calK(Z)$.
	\end{theorem}
	
	The structure of the birational K\"ahler cone is completely understood \cite{MO} for manifolds of $OG10$ type. 
	\begin{definition}
		A primitive integral $(1,1)$-class $D$ is a \emph{wall divisor} if
		$q_Z(D)<0$ and $\gamma(D)^\perp$ is disjoint from $\mathcal{BK}(Z)$ for
		every $\gamma\in\Mon^2_{\mathrm{Hdg}}(Z)$.
	\end{definition}
	
	\begin{proposition}[\cite{MO}]\label{wall divisor}
		A primitive class $D\in\NS(Z)$ is a wall divisor if and only if
		\[
		(q_Z(D),\operatorname{div}_{\Lambda}(D))
		\in \{(-2,1),(-6,3),(-4,1),(-24,3)\}.
		\]
	\end{proposition}
	Note that the above proposition is a numerical criterion, and says nothing about effectivity of the wall divisors.
	
	Define $\markman\subset \mongardi$ to be the set of primitive vectors of $\Lambda$ of types
	$(-2,1)$ and $(-6,3)$, and $\mongardi$ the set of primitive vectors of all
	four types in Proposition~\ref{wall divisor}. By \cite[Proposition 3.1]{MO}, a primitive divisor $D\in \NS(Z)$ belongs to $\markman$ if and only if some nonzero multiple is a stably prime exceptional divisor on $Z$.
	
	\begin{theorem}\label{bir cone}\cite[Theorem 3.2]{MO}
		Let $Z$ be a manifold of OG10 type. Then, the birational K\"ahler cone $\mathcal{BK}(Z)$ of $Z$ is an open set inside one of the components of
		\begin{equation}
			\calC_Z\setminus \bigcup_{v\in \markman\cap H^{1,1}(Z)} v^\perp.
		\end{equation} 
		
		The K\"ahler cone $\mathcal{K}(Z)$ of $Z$ is an open set inside one of the components of \begin{equation}
			\mathcal{C}(Z)\setminus \bigcup_{v\in \mathcal{W}\cap H^{1,1}(Z)} v^\perp.
		\end{equation} 
	\end{theorem}
	
	\begin{remark}\label{rem: MBM classes}
		The definition of wall divisors is equivalent to that of MBM classes \cite{AV20}. Recall that via the Beauville-Bogomolov-Fujiki form, we have an isomorphism $H_2(Z,\bQ)\cong H^2(Z,\bQ)$. The class corresponding to a curve $C$ is the unique $c\in H^2(Z,\bQ)$ satisfying $q_Z(\alpha, c)=\alpha\cdot C$ for every $\alpha\in H^2(Z,\bQ)$.
		We identify $H_2(Z,\bZ)=H^2(Z,\bZ)^*\subset H^2(Z,\bQ)$.
	\end{remark}

\subsection{Symplectic contractions and reflexive forms}\label{subsec: sing HK}
We will also need to consider the singular analogue of hyperk\"ahler manifolds. 
To this end, let $Z$ be a normal compact K\"ahler space, and let
$j:Z_{\mathrm{reg}}\hookrightarrow Z$ denote the inclusion.
We write
\[
\Omega_Z^{[p]}:=(\Omega_Z^p)^{**}
=j_*\Omega_{Z_{\mathrm{reg}}}^p
\]
for the sheaf of reflexive $p$-forms.

A \textbf{symplectic variety} is a normal compact K\"ahler space equipped with a closed, nondegenerate holomorphic two-form $\sigma$ on the smooth locus $Z_{reg}$, whose pullback $\pi^*\sigma$ extends to a holomorphic form on any resolution $\pi:\widetilde{Z}\to Z$.
Symplectic varieties have rational Gorenstein singularities
\cite[Theorem~3.4]{BakkerLehn22}. 

A symplectic variety $Z$ is called \textbf{primitive symplectic} if, in addition $H^1(Z,\mathcal O_Z)=0,$ and $H^0(Z,\Omega_Z^{[2]})=\mathbb C\sigma.$

Finally, an \textbf{irreducible symplectic} variety $Z$ is a primitive symplectic variety for which every finite, surjective quasi-\'etale morphism $f:Y\to Z$ with $Y$ connected and normal, the graded algebra of global reflexive forms on $Y$ is generated by $f^{[*]}\sigma$.
Here, \textbf{quasi-\'etale} means \'etale in codimension one.

A \textbf{symplectic resolution} of a symplectic variety $Z$ is a resolution
$\varphi:\widetilde{Z}\to Z$ for which the extension of $\varphi^*\sigma$
is nondegenerate everywhere on $\widetilde{Z}$.

We will also consider \textbf{symplectic contractions} $\varphi:Z\to \overline{Z}$ with $Z$ a smooth hyperk\"ahler manifold and $\overline{Z}$ compact K\"ahler. 
It follows by \cite[Example 3.2(1)]{BakkerLehn22} that in this case $\overline{Z}$ is a primitive symplectic variety and $\varphi$ is a symplectic resolution.
The contraction is called \emph{small} if $\operatorname{Exc}(\varphi)$ has codimension at least two in $Z$; in this case, $\overline{Z}$ is an irreducible symplectic variety. Indeed, $\overline{Z}$ is dominated by the hyperk\"ahler $Z$ and is simply connected, and the result follows from \cite[Proposition 3.15]{BCGPSV}

We will need to compare cohomology of a symplectic contraction. Denote by $N_1(Z)$ the abelian group of algebraic 1-cycles modulo numerical equivalence, and $N_1(Z/\overline{Z}):=\ker(\varphi_*:N_1(Z)\rightarrow N_1(\overline{Z}))$.
 It is generated by algebraic cycles contracted by $\varphi$.

\begin{lemma}[{\cite[Lemma~3.5]{bakkerlehn}}]
	\label{H2 of contraction}
	Let $\varphi:Z\to \overline{Z}$ be a symplectic contraction with $Z$ an irreducible holomorphic symplectic manifold and $\overline{Z}$ compact K\"ahler. Then 
	$\varphi^*:H^2(\overline{Z},\mathbb Z)\hookrightarrow H^2(Z,\mathbb Z)$ is injective, with equality on transcendental lattices.
	The restriction of $q_Z$ to $H^2(\overline{Z},\bZ)$ is non-degenerate, with orthogonal complement is given as $N(Z/\overline{Z}):=(N_1(Z/\overline{Z})_\bQ)$. 
\end{lemma}

Let $\varphi:Z\to\overline Z$ be a symplectic contraction with $Z$ a smooth hyperk\"ahler manifold as above, and let $N:=N(Z/\overline Z)\subset H^2(Z,\mathbb Z)$ be the negative-definite lattice.
Assume further that $b_2(Z)>5$. By \cite[Lemma 5.7]{bakkerlehn}, the lattice $N_{\mathbb Q}$ is generated by wall divisors.

Let $\mathcal W_N$ denote the set of primitive wall divisors contained in $N$. Following \cite[Definition 3.26]{bakkerlehn}, the \textbf{resolution K\"ahler chambers} of $\varphi$ are the connected components of
\[\mathcal C_Z\setminus \bigcup_{D\in\mathcal W_N}D^\perp.
\]
We denote by $\mathcal R_N$ the unique resolution chamber containing the K\"ahler cone $\mathcal K_Z$.

Since $N$ is negative definite and wall divisors have bounded Beauville--Bogomolov square, the set $\mathcal W_N$ is finite. 
For each pair $\{D,-D\}\subset\mathcal W_N$, we can choose the sign so that $q_Z(D,\omega)>0$ for a K\"ahler class $\omega$. 
This condition is independent of the choice of $\omega$, since the K\"ahler
cone is connected and disjoint from $D^\perp$. 
Writing $\mathcal W_N^+$ for the resulting set of oriented wall divisors, we have
\[
\mathcal R_N=
\left\{
x\in\mathcal C_Z:
q_Z(x,D)>0
\text{ for every }D\in\mathcal W_N^+
\right\}.
\]

The resolution chamber is generally larger than the K\"ahler cone: only the hyperplanes orthogonal
to wall divisors in $N$ are removed (compare with Theorem \ref{bir cone}).
Moreover, the closure of $\mathcal R_N$ has a face that is contained in $N_{\mathbb R}^\perp$, corresponding to the contracted curve classes.

The resolution chamber is preserved under deformations for which $N$ remains of Hodge type $(1,1)$ see \cite[Definition 3.26]{bakkerlehn}.
We will use the following criterion of Bakker--Lehn.

\begin{proposition}[{\cite[Corollary 5.16(2)]{bakkerlehn}}]
	\label{prop:BL-resolution-chamber}
	Let $\pi:Z\to \overline{Z}$ be a symplectic contraction with $b_2(\overline Z) >4$. Let $f:H^2(Z,\bZ)\to H^2(Z',\bZ)$  be a parallel transport operator for which $f(N)$ remains Hodge. Then $f$ extends to a simultaneously resolved parallel transport operator if and only if the image of the resolution K\"ahler cone $R$ of $Z$ contains the K\"ahler cone of $Z'$.
\end{proposition}

We will also use the following criterion of Liu, Liu and Xu.

\begin{proposition}[{\cite[Proposition~3.5]{LLX}}]\label{prop: irr sympl crit}
	Let $(Z,\sigma)$ be a projective symplectic variety and let $\pi:Z\to B$ be a surjective morphism onto a normal projective variety with Lagrangian general fibers. If the connected components of the very general fibers of $\pi$ are simple abelian varieties and $\pi$ is non-isotrivial, then $(Z,\sigma)$ is an irreducible symplectic variety.
\end{proposition}

	\section{$G$-cubic fourfolds and the LSV construction}\label{sec: G-cubics}
	
	In this paper, we will consider hyperk\"ahler manifolds of $OG10$ type that are constructed from a cubic fourfold, via the construction of \cite{LSV}, and generalised in \cite{Sacca}. To this end, we recall the construction in Section \ref{subsec:LSV}, and discuss induced birational actions in Section \ref{subsec: Gcubic}.
	
		\subsection{Cubic fourfolds and LSV manifolds}\label{subsec:LSV}
	Let $X\subset \bP^5$ be a smooth cubic fourfold. Let $B:=(\bP^5)^\vee$ be the space of hyperplane sections, with $U\subset B$ the open set parametrising smooth hyperplane sections $Y_H=X\cap H$. 
	Let $\pi_U:J_U\rightarrow U$ be the Donagi-Markman fibration; i.e. the family of principally polarised intermediate Jacobians $J(Y_H)$ of the smooth hyperplane sections $Y_H$. 
	The total space $J_U$ has a holomorphic symplectic form by \cite{MR1397273}. 
	We recall the following result:
	
	\begin{theorem}(\cite{LSV},\cite{Sacca})\label{thm: Saccca model}
		Let $X\subset \bP^5$ be a smooth cubic fourfold, and let $\pi_U:J_U\rightarrow U\subset B$ be the Donagi-Markman fibration. 
		Then there exists a smooth projective irreducible symplectic compactification $Z$ of $J_U$ of $OG10$ type with a morphism $\pi:Z\rightarrow B$ extending $\pi_U$.
	\end{theorem}
	
	Note that the hyperk\"ahler manifold $Z$ may not be unique, only up to birational transformations that preserve the Lagrangian fibration. 
	We call $Z$ an \textbf{LSV manifold} associated to $X$.
	The fibration $\pi:Z\to B$ admits a rational section, given by the closure of the zero points of each smooth fiber.
	As a consequence, $Z$ always admits an antisymplectic birational involution $\tau\in\Bir(Z)$ which acts by $x\mapsto -x$ on the smooth fibers of the Lagrangian fibration.
	
	The hyperk\"ahler manifold $Z$ is always projective, with two distinguished divisor classes, namely $f:=\pi^*\calO_B(1)\in \NS(Z)$, and the relative theta-divisor $\Theta\in \NS(Z)$. 
	Further, we have $\langle f, \Theta\rangle \cong U\subset \NS(Z)$ \cite[Lemma 3.5 and Proposition 3.6]{Sacca}.
	
	For the cubic fourfold $X$, we let $h$ denote the hyperplane class, and define:
	$$H^4(X,\bZ)_{prim}=\langle h^2\rangle^\perp,\qquad A(X)=H^4(X,\bZ)\cap H^{2,2}(X), \qquad A(X)_{prim}=A(X)\cap \langle h^2\rangle^\perp.$$
	We denote by $\cubic$ the lattice $H^4(X,\bZ)_{prim}$ equipped with the negative intersection pairing. and weight-two Hodge structure obtained via a Tate twist.  
	
	\begin{theorem}\cite[Theorem 4.6]{DMS}\label{thm:DMS}
		Let $X$ be a smooth cubic fourfold and $\pi:Z\rightarrow B$ an associated LSV manifold. 
		Then there is a Hodge isometry
		$$\cubic \simeq f^\perp/\bZ f \simeq \langle \Theta, f\rangle^\perp \subset H^2(Z,\bZ).$$ In particular,
		$$H^2(Z,\bZ)\cong\langle \Theta, f\rangle \oplus \cubic,\qquad \NS(Z)=\langle \Theta, f\rangle \oplus A(X)_{prim}(-1).$$
	\end{theorem}
	
	\subsection{Induced symplectic actions}\label{subsec: Gcubic}
	A $G$-cubic is a pair $(X,G)$ with $X\subset \bP^5$ a smooth cubic fourfold, and $G\leq \Aut(X)$ a finite group of automorphisms. The group $G$ is \textbf{symplectic} if its induced action on $H^{3,1}(X)$ is trivial, and we denote the group of symplectic automorphisms of $X$ by $\Aut_S(X)$.
	
	\begin{definition}\label{defn: inducible}
		We say that $G$ is inducible if $[G:G_S]\leq 2$, where $G_S=G\cap \Aut_S(X)$.
	\end{definition}
	
	Each element $g\in G$ acts on the space of hyperplane sections of $X$, and hence induces a  birational transformation $\widetilde g$ on the intermediate Jacobians. Recall that any LSV manifold $Z$ associated to $X$ admits an anti symplectic birational involution $\tau$ acting as $-\id$ on the generic fiber.
	\begin{theorem}\cite[Theorem 1.3]{MM25b}\label{thm: induced groups}
		Let $(X,G)$ be a $G$-cubic with $G$ inducible. Then for any LSV manifold $Z$ associated to $X$ there is an embedding of $G$ into the group $\Bir_S(Z)$, where 
		$g\mapsto \widetilde g$ if $g\in G_S$, or $g\mapsto \tau\circ \widetilde g$ otherwise.
	\end{theorem}
	We also denote by $G\leq \Bir_S(Z)$ the induced group of symplectic birational transformations of $Z$.
	
	\begin{proposition}\label{prop: NS(Z)}
		Let $(X,G)$ be a very general $G$-cubic with $G$ inducible. Let $Z$ be any associated LSV manifold with $G\leq \Bir_S(Z)$. Then
		$$\NS(Z)=\langle \Theta, f\rangle\oplus \Lambda_G, \qquad \Lambda_G\cong A(X)_{prim}(-1).$$
	\end{proposition}
	\begin{proof}
		Since $G$ acts symplectically and fixes both $\Theta$ and $f$,
		we have $\Lambda_G\subset M:=\langle\Theta,f\rangle^\perp\cap\NS(Z).$
		By \cite[Theorem 5.1]{Sacca}, restriction to the generic fiber and the Abel--Jacobi map give natural isomorphisms
		\[
		M\cong\mathrm{MW}(\pi)\cong A(X)_{\mathrm{prim}}.
		\]
		As $\tau$ acts by $-1$ on the group of rational sections,
		the induced action of $g$ on $M$ corresponds to
		$\epsilon g^*$ on $A(X)_{\mathrm{prim}}$, where $\epsilon = 1$ if $g\in G_S$ and $\epsilon =-1$ otherwise. Since $X$ is very general, $A(X)_{prim}$ is exactly the coinvariant lattice for the action of $\epsilon g^*$ on $H^4(X,\bZ)_{prim}$, hence $M^G=0$. The result now follows from
		Theorem \ref{thm:DMS}.
	\end{proof}
	
	\section{A singular LSV model with a regular action}\label{sec: singular LSV}
	
	Let $(X,G)$ be a very general $G$-cubic with $G\leq \Aut(X)$ an inducible finite group as in Definition \ref{defn: inducible}. 
	Let $\pi: Z\to B$ be an associated LSV manifold and let $G\leq \Bir_S(Z)$ be the group of induced symplectic birational transformations. By Proposition \ref{prop: NS(Z)},
	$$\NS(Z)=\langle \Theta, f\rangle \oplus \Lambda_G, \qquad \Lambda_G\cong A(X)_{prim}(-1).$$
	
	The aim of this section is to construct a singular projective model $\overline{Z}$ of $Z$ on which the induced action is regular.
	We will prove the following theorem:
	
	\begin{theorem}\label{thm: singular LSV}
		Let $(X,G)$ be a very general $G$-cubic with $G$ inducible as above. Assume that $(\Lambda_G)_\bQ$ is spanned by wall divisors. Then there exists an LSV model $\pi:Z\to B$ where $\Theta$ is $\pi$-nef, and a small symplectic contraction $\varphi:Z\rightarrow \overline{Z}$ such that:
		\begin{enumerate}
			\item $\overline{Z}$ is a normal projective irreducible symplectic variety
			\item the induced $G$-action is faithful, regular and symplectic;
			\item there is a Lagrangian fibration $\overline{\pi}:\overline{Z}\to B$ with $\pi=\overline{\pi}\circ\varphi$, and $\varphi$ is an isomorphism over $U$;
			\item under pullback, $H^2(\overline{Z},\bQ)= \Lambda_G^\perp\subset H^2(Z,\bQ)$.
		\end{enumerate}
		In particular, $G$ acts trivially on $H^2(\overline{Z},\bQ)$.
	\end{theorem} 
	
	\begin{remark}\label{rem: gen by wall}
		The hypothesis that $\Lambda_G$ is generated over $\bQ$ by wall-divisors is true for all $G\leq \Bir_S(Z)$ induced from a group of automorphisms of a cubic fourfold. One can check case by case that the sublattice spanned by wall divisors does indeed generate $\Lambda_G$ via the results of \cite[Tables 4 and 5]{MM25b}. Since we don't reproduce this verification here, we retain the hypothesis.
	\end{remark}
	
	In Section \ref{prefered model}, we prove that we choose the LSV manifold $Z$ such that $\pi$ is $\pi$-semiample, before proving Theorem \ref{thm: singular LSV} in Section \ref{regular}. In Section \ref{general contract}, we generalise the contraction statement to prove Theorem \ref{mainthm: contraction} for all hyperk\"ahler manifolds with $b_2(Z)\geq 5$.
	
	\subsection{A preferred smooth LSV model}\label{prefered model}
	Note that if the LSV fibration $\pi:Z\rightarrow B$ has irreducible fibers, the relative theta divisor $\Theta$ is $\pi$-ample. In the cases we consider, we will not have irreducible fibers, but we prove that one can always choose an LSV manifold $Z$ such that $\Theta$ is $\pi$-nef.	

\begin{lemma}\label{lemma: theta rel nef}
	For every smooth cubic fourfold $X$, there exists an associated LSV manifold $\pi: Z\rightarrow B$	on which the closure $\Theta\subset Z$ of the relative theta divisor is $\pi$-nef. In fact, $\Theta$ is $\pi$-semiample.
\end{lemma}
\begin{proof}
	Let $\pi_0:Z_0\rightarrow B$ be the LSV manifold constructed via Sacc\`a's construction as in Theorem \ref{thm: Saccca model} with relative theta divisor $\Theta_0$. Recall that $\Theta_0$ restricts to the principal theta polarisation of the generic fiber of $\pi_0$, and is therefore ample on the generic fiber. Hence $\Theta_0$ is $\pi_0$-big. On the other hand, $\Theta_0$ is the closure of the theta divisor on the generic fiber, and thus contains no vertical prime divisors. It follows that $\Theta_0$ is movable over $B$.
	
	Choose a rational $0<\varepsilon$ sufficiently small such that the pair $(Z_0,\varepsilon\Theta_0)$ is klt. Since $K_{Z_0}\sim 0$ and $\varepsilon\Theta_0$ is big over the base $B$, we can run a $(K_{Z_0}+\varepsilon\Theta_0)$-MMP over the base $B$. 
	By \cite[Theorem 1.1 and Corollary 1.4.2]{BCHM}, this MMP terminates with a good relative minimal model $\varphi:Z_0\dashrightarrow Z$.
	
	By \cite[Lemma 1.12]{Sacca}, the prime divisors contracted by $\varphi$ are the divisorial components of the base locus $\mathbf{B}(K_{Z_0}+\varepsilon\Theta_0/B)=\mathbf{B}(\Theta_0/B)$. 
	There are no such components, so $\varphi:Z_0\dasharrow Z$ is small.
	It follows that $Z$ is a $\bQ$-factorial terminal symplectic variety birational to $Z_0$, and is hence smooth by \cite[Proposition 6.5]{GrebLehnRollenske}. 
	Thus $Z$ is again a projective hyperk\"ahler manifold with $\Theta$ nef and semiample over $B$. Over the open locus where the intermediate Jacobian fibration is smooth, $\Theta_0$ is relatively ample. 
	Therefore no step of the MMP modifies this open locus, so $\pi:Z\to B$ compactifies the same Donagi--Markman fibration and $\Theta$ is the closure of the same relative theta divisor.
\end{proof}

From now on, we assume that the LSV manifold associated to $X$ is chosen such that $\Theta$ is $\pi$-nef over $B$.	

\subsection{Regularising the action}\label{regular}
	We can now prove Theorem \ref{thm: singular LSV}.
	
	\begin{proof}[Proof of Theorem \ref{thm: singular LSV}]
		Let $(X,G)$ be a very general cubic fourfold with $G\leq \Aut(X)$ inducible, and choose $Z$ as in Lemma \ref{lemma: theta rel nef}, with $\NS(Z)=\langle \Theta, f\rangle\oplus \Lambda_G$. 
		Since $f$ is nef, we see that for $\gamma\in \Lambda_G$ a class of a wall divisor we have $\gamma^\perp\cap \Nef(Z)\neq \varnothing$.
		By Lemma \ref{lemma: theta rel nef}, $\Theta$ is $\pi$-semiample. Thus for $m$ sufficiently divisible and $b\gg 0$ suitably large, the divisor $m(\Theta+bf)$ is globally generated. In particular, $H:=\Theta+bf$ is nef, and since $q_Z(H)>0$, it is also big.
		
		Replace $H$ by  $H'=H+f$, preserving both bigness and nefness. 
		If $C\subset Z$ is an irreducible curve such that $H'\cdot C=0$, then $C\cdot H+C\cdot f =0$, and it follows that $C\cdot f=0$. 
		In particular, the curve $C$ is contained in a fiber of $\pi$, and $\Theta\cdot C=0$. 
		Choose $m>0$ such that $mH'$ is Cartier. 
		The basepoint-free theorem then implies that $|kmH'|$ is basepoint-free for $k\gg 0$.
		Let $\varphi: Z\rightarrow \overline{Z}$ be the Stein factorisation of the morphism defined by this linear system. 
		This morphism is birational, and a curve is contracted if and only if $C\cdot H'=0$. 
		Thus every curve contracted by $\varphi$ is also contracted by $\pi$, and there exists a unique morphism  $\overline\pi:\overline Z\longrightarrow B$ such that $\pi=\overline\pi\circ\varphi.$
		
		Over the open set $U\subset B$ parametrizing smooth cubic threefolds, the restriction of $\Theta$ to every fiber is ample. Thus $\varphi$ is an isomorphism over $\pi^{-1}(U)$. 
		In particular, the general fibers of $\overline\pi$ are the same Lagrangian abelian fivefolds as those of $\pi$, and $\overline\pi$ is a Lagrangian fibration. 
		
		Finally, $G$ preserves the classes of $\Theta$ and $f$, and hence $H'$. The action of $G$ is an isomorphism in codimension one, and so acts on the graded section ring
		$$R(Z,mH') =\bigoplus_{r\geq0} H^0\bigl(Z,\calO_Z(rmH')\bigr).$$ Since $\overline{Z}=\Proj R(Z,mH')$, it therefore induces a regular iaction of $G$ on $\overline Z$ such that $\varphi\circ g=\overline g\circ \varphi$ for every $g\in G$. Since the group actions agree where $\varphi$ is an isomorphism, the induced action $\overline{G}$ is symplectic.
		
		The variety $\overline Z$ is normal, projective and symplectic.
		By Lemma~\ref{lem: small} below, the contraction
		$\varphi:Z\to\overline Z$ is small, and it follows that
		$\overline Z$ is an irreducible symplectic variety.
		This completes the proof of~(1)--(3).
		Proposition~\ref{prop: coho of barZ} below proves the
		remaining claims.
	\end{proof}
	
	\begin{lemma}\label{lem: small}
		The contraction $\varphi: Z\to \overline{Z}$ is small.
	\end{lemma}
	\begin{proof}
		Suppose that a prime divisor $E$ is contracted. Both $H'$ and $f$ are pulled back from $\overline Z$, and since $\varphi_*E=0$ we see that $E$ must belong to $\Lambda_G$. The primitive generator of the ray of a prime exceptional divisor on an $OG10$ manifold has square $-2$, or square $-6$ and divisibility $3$, by Proposition~\ref{wall divisor}. The image of the period map for smooth cubic fourfolds excludes both types of classes in $\Lambda_G=A(X)_{\mathrm{prim}}(-1)$ \cite[Theorem 1.1]{laz10}, a contradiction.
	\end{proof}
	
	\begin{proposition}\label{prop: coho of barZ}
		Under the hypothesis of Theorem \ref{thm: singular LSV}, we have
		$$H^2(\overline{Z},\bQ) = (\Lambda_G)^\perp\subset H^2(Z,\bQ),$$ and $G$ acts trivially on $H^2(\overline{Z},\bQ)$.
	\end{proposition}
	\begin{proof}
		A curve $C$ that is contracted by $\varphi$ intersects both $\Theta$ and $f$ to 0, and so the class $[C]\in H_2(Z,\bQ)\subset H^2(Z,\bQ)$ is orthogonal to $$\langle \Theta, f \rangle_{\bQ}\cong U_{\bQ}\subset \NS(Z)_\bQ.$$ Thus $N_1(Z/\overline{Z})_{\bQ}\subset (\Lambda_G)_{\bQ}.$
		
		Conversely, we are assuming that $\Lambda_G$ is spanned by primitive wall divisors $D_1,\dots D_r$ over $\bQ$ such that $H'\cdot D_i=0$, i.e.,  $H'\in D_i^\perp\cap\overline \Nef(Z)$. After replacing $D_i$ with $-D_i$ if necessary, we can assume $D_i\cdot A>0$ for an ample class $A\in \NS(Z)$. 
		Let $\gamma_i\in N_1(Z)_\bQ$ be the dual curve-class to $D_i$. 
		Since $D_i$ is a wall divisor and $q_Z(D_i,A)>0$, we have $q_Z(D_i,\omega)>0$ for every K\"ahler class $\omega$. Thus $\gamma_i$ belongs to $\overline{\mathrm{NE}}(Z)$ by duality.
		There exists an ample Cartier divisor $L$ on $\overline{Z}$ with $mH'=\varphi^*L$, and we see that $$L\cdot \varphi_*\gamma_i=\varphi^*L\cdot \gamma_i=m(H'\cdot D_i)=0.$$ Since $L$ is ample, we have $\varphi_*\gamma_i=0$. 
		Thus  $D_i\in N_1(Z/\overline{Z})_{\bQ}$ and $N_1(Z/\overline{Z})_{\bQ}=(\Lambda_G)_\bQ$. By Lemma \ref{H2 of contraction}, $H^2(\overline{Z},\bQ)$ injects into $H^2(Z,\bQ)$ with orthogonal complement $N_1(Z/\overline{Z})_\bQ$, and the claim follows.
	\end{proof}
	
	Geometrically, it is not clear from the above argument what is contracted on $Z$. One needs some additional case by case analysis, which we will undertake in later sections. However, we immediately obtain the following by applying \cite[Proposition 3.10]{BCGPSV}:
	
	\begin{corollary}\label{cor: norm is HSV}
		Let $(X,G)$ be a very general $G$-cubic with $G$ inducible and cyclic, and let $\varphi:Z\to \overline{Z}$ the contraction of Theorem \ref{thm: singular LSV}. Let $F\subset \Fix(G, \overline{Z})$ be a positive-dimensional irreducible component which meets $\overline{Z}_{reg}$. Then the normalisation of $F$ is a symplectic variety.
	\end{corollary}

	\subsection{Generalising the result}\label{general contract}
	In fact, we can prove the following more general result.
	
	\begin{theorem}\label{thm: contract to regular}
		Let $Z$ be a projective hyperk\"ahler manifold with $b_2(Z)\geq 5,$ and let $G\leq \Bir_S(Z)$ be a finite group of symplectic birational transformations. Let $\Lambda_G$ be the coinvariant lattice for the action of $G$ on $\Lambda:=H^2(Z,\bZ)$ and suppose that $\Lambda_G\otimes \bQ$ is generated by wall divisors.
		
		Then there exists a smooth projective hyperk\"ahler manifold $Z'$, birational to $Z$, and a small symplectic contraction $\varphi:Z'\to \overline Z$ such that:
		\begin{enumerate}
			\item the group $G$ induces a faithful regular symplectic action on $\overline{Z}$,
			\item under pullback, $H^2(\overline{Z},\bQ)=\Lambda_G^\perp\subset H^2(Z,\bQ)$,
		\end{enumerate}
		In particular, $G$ acts trivially on $H^2(\overline{Z},\bQ)$.
	\end{theorem}
	\begin{proof}
		Take an ample class $a\in \NS(Z)$, and set $h_0=\sum_{g\in G} g^*a$. Then $h_0$ is  $G$-invariant, and $q_Z(h_0)>0$, and so contained in the movable cone of $Z$. 
		One can choose a rational invariant class $h$ sufficiently close to $h_0$ such that $q_Z(h,D)=0$ if and only if $D\in \Lambda_G$ is an algebraic wall divisor.
		By local finiteness, $h$ is in the closure of an adjacent chamber in the fundamental exceptional chamber, hence in the closure of the K\"ahler cone of a birational model $Z'$ by \cite[Theorem 2.12]{AV21}. Thus $h$ is nef on $Z'$, and since $q(h)>0$, it is also big. The basepoint-free theorem gives a contraction $\varphi:Z'\to \overline{Z}$ with $h=\varphi^*A$ for an ample rational class $A $ on $\overline{Z}$. 		
		
		Note that the contraction $\varphi$ is small - indeed, if $\varphi$ contracted a prime divisor $E$, we would have that $q(h,E)=0$ and so $q(E)<0$. The effective divisor $E$ cannot belong to $\Lambda_G$; if it did, then $\sum_{g\in G}g^*E =0$, which is impossible.
		 Moreover, $G$ preserves the complete linear system $|mh|$, so it acts regularly on its image $\overline Z$. This action is faithful and symplectic since it agrees birationally with the given action.
		
		The walls through $h$ cut out the nef face defining $\varphi$, and their normals span $\Lambda_G\otimes \bQ$ by hypothesis. Under Beauville--Bogomolov duality, the contracted curves also span $\Lambda_G\otimes \bQ$ \cite[Corollary~4.3]{AV21}. Lemma~\ref*{H2 of contraction} therefore gives
		$\varphi^*H^2(\overline Z,\Q)=N_\Q^\perp .$
	\end{proof}
	
	\begin{remark}
		We do not require the representation of $G$ on $H^2(Z,\bZ)$ to be faithful. In particular, the theorem	holds for all known types of hyperk\"ahler manifolds. If $\Lambda_G=0$, then $G$ already acts regularly on $Z$ and we may take $\varphi=\id_Z$.
	\end{remark}

	\section{Equivariant locally trivial deformations}\label{sec:deformation}
	
	Let $Z$ be a projective hyperk\"ahler manifold with $G\leq \Bir_S(Z)$ a finite group. Let $\varphi:Z\to\overline Z$ be the contraction constructed in Section~\ref{sec: singular LSV}.
	By Theorem \ref{thm: contract to regular}, the induced action of $\overline{G}$ on $H^2(\overline Z,\mathbb Q)$ is trivial.
	In this section, we show that the regular action on $\overline Z$ extends over its locally trivial deformation space, and that the fixed locus deforms locally trivially.
	Note that results in this section hold more generally than the LSV situation.
	
	Recall from \cite[Theorem 1.1]{bakkerlehn} that the base space $\Def^{lt}(\overline{Z})$ of the universal locally trivial deformation space of $\overline{Z}$ is smooth and there is an isomorphism $$\Def^{lt}(\overline{Z})\cong \Def(Z, N)$$ for $N=N_1(Z/\overline{Z})\subset H_2(Z,\bZ)$. 

	\begin{theorem}\label{thm: extend group action}
		Let $\varphi:Z\to \overline{Z}$ be a symplectic resolution of a symplectic variety with $Z$ a hyperk\"ahler manifold. 
		Let $G\leq \Aut(\overline{Z})$ be a finite group acting regularly, and assume that $G$ acts trivially on $H^2(\overline{Z},\bQ)$ for every $g\in G$. Then, after possibly shrinking the base, $G$ extends uniquely to a fiberwise regular action on the universal locally trivial deformation $\overline{\mathcal{Z}}\to \Def^{lt}(\overline{Z}).$ 
	\end{theorem}
	
	\begin{proof}
		Let $g\in G\leq \Aut(\overline{Z})$; this automorphism induces an automorphism of the universal family $\overline{\mathcal{Z}}\to \Def^{lt}(\overline{Z}).$ Let $\gamma_g: (\Def^{lt}(\overline{Z}),0)\to (\Def^{lt}(\overline{Z}),0)$ be the corresponding automorphism of the base. Let $\calP:(\Def^{lt}(\overline{Z}),0)\to \Omega(\overline{Z})$ be the locally trivial period map; it is a local isomorphism by \cite{bakkerlehn}. The element $g$ acts trivially on $H^2(\overline{Z},\bQ)$, and hence acts trivially on the period domain. It follows that $\calP\circ\gamma_g=\calP$. After possibly shrinking $\Def^{lt}(\overline{Z})$ to ensure $\calP$ is injective, this implies that $\gamma_g=\id$ on the base. Thus the automorphism of $\overline{\mathcal{Z}}$ acts fiberwise over the base.
	\end{proof}
	
	We immediately obtain the following:
	
	\begin{corollary}\label{cor: fix def}
		Let $\overline{\mathcal{Z}}\to \Def^{lt}(\overline{Z})$ be as above. Then $\overline{\mathcal{Z}}^G\to \Def^{lt}(\overline{Z})$ is a locally trivial deformation of $\overline{Z}^G$.
	\end{corollary}
	\begin{proof}
		Let $x\in \overline Z^G$. By Theorem \ref{thm: extend group action}, $G$ acts on $\Def^{lt}(Z)$ trivially, and we can choose the local trivialisation at $x$ to be $G$-equivariant \cite[proof of Proposition~6.2]{Graf18Approx}, \cite[proof of Proposition~5.4]{GrafSchwald21}. Restricting this trivialisation to the fixed locus gives the result.
	\end{proof}
	
	\begin{definition}
		Let $\Phi: \calZ\to \overline{\calZ}$ be a family over a simply connected smooth analytic base $S$ such that $\calZ\to S$ is a smooth proper family of hyperk\"ahler manifolds of a fixed deformation type, $\overline{\calZ}\to S$ is a proper and locally trivial family of compact K\"ahler, symplectic varieties such that every fiber 
		$$\varphi_s:Z_s\to \overline{Z}_s$$ is a small projective symplectic contraction. Then we call such a family \textbf{locally trivial family of small symplectic contractions}.
	\end{definition}
	
	For such a family, we write $V_s:=\varphi_s^*H^2(\overline{Z}_s,\bQ)\subset H^2(Z_s,\bQ)$, and set $N_{\varphi_S}:=H^2(Z_s,\bZ)\cap V_s^\perp. $ It follows that $N_{\varphi_S}\otimes \bQ$ is identified with $N^1(Z_s/\overline{Z}_s)\otimes \bQ$.
	
	\begin{theorem}\label{thm: deform}
	
		Let $\Phi: \calZ\to \overline{\calZ}$ be a locally trivial family of small symplectic contractions. Suppose that for a fixed point $s_o\in S$, there exists $G\leq \Aut(\overline{Z}_0)$ a finite group acting trivially on $H^2(\overline{Z}_0,\bQ)$. 
		
		Then the action of $G$ extends uniquely to a fiberwise regular $G$-action on $\overline{\calZ},$ and a birational fiberwise $G$-action on $\calZ$, whose actions on $H^2(Z_s,\bZ)$ are identified via parallel transport.
	\end{theorem}
	\begin{proof}
		By \cite[Main Theorem]{DO}, the groups of automorphisms of the fibers $\overline Z_s$ that act trivially on $H^2(\overline Z_s, \bQ)$ form a local system on $S$. Since $S$ is simply connected, the action of $G$ on $\overline Z_0$ extends uniquely to a fiberwise regular action on $\overline \calZ$, and conjugating with $\Phi$ gives the birational action on $\calZ$. 
		
	Let us work over a ball in $S$, and let $\mathcal U=\Phi^{-1}(\overline \calZ^{reg})$. Note that $U_z=\varphi_s^{-1}(\overline Z_s^{reg})$ for every $s\in S$. In particular, $G$ acts regularly on $\mathcal U$. We have the following diagram:
	\[\begin{tikzcd}
		H^2(\calZ, \bZ)\arrow[r]\arrow[d]& H^2(\mathcal U,\bZ)\arrow[d]\\
		H^2(Z_s, \bZ)\arrow[r] &H^2(U_s,\bZ)
	\end{tikzcd}\]
	where all four maps are restriction maps. The horizontal maps are both isomorphisms since the contractions are small contractions. The map $H^2(\calZ, \bZ)\to H^2(Z_s,\bZ)$ is an isomorphism by Ehresmann's theorem, and hence the map $H^2(\calU, \bZ)\to H^2(U_s,\bZ)$ is also an isomorphism, necessarily $G$-equivariant, as required.
	\end{proof}

	In the following sections, we apply these results by comparing the contraction $\varphi:Z\to\overline Z$ with contractions arising
	from moduli spaces of sheaves on K3 surfaces. 

	\section{The symplectic involution}\label{sec: main thm proofs}

	Let $Z$ be a projective hyperk\"ahler manifold of $OG10$ type and let $\iota\in \Bir_S(Z)$ be an involution of Nikulin type. Set $G=\langle \iota\rangle$, and recall that $\Lambda_G:=H^2(Z,\bZ)_G\cong E_8(-2)$. Then $\Lambda_G$ is generated by classes of square $-4$, which are wall divisors by Proposition \ref{wall divisor}. Thus, after possibly replacing $Z$ by a birational hyperk\"ahler model, we obtain by Theorem \ref{thm: contract to regular} a small symplectic contraction $\varphi:Z\to \overline Z$ on which the induced involution $\overline\iota$ is regular.
	
	In Section \ref{sec:contraction} we will describe the exceptional locus of this contraction, by using the deformation arguments of Section \ref{sec:deformation} to deform to an example where the contraction is explicit. In Section \ref{sec:fixed locus} we will describe the fixed locus of $\overline\iota$. In Section \ref{sec:cubic case} we will specialise to the case where $Z$ is an LSV manifold and $\iota$ is induced from a cubic fourfold, and will prove Theorem \ref{mainthmprym}. Finally, in Section \ref{sec:second betti number} we will compute the second betti number of the six dimensional component $F$. This proves Theorem \ref{mainthmA} (1), (2), excluding the Euler characteristic calculation of $F$, which we postpone to Section \ref{sec: cohomology}.

	\subsection{The contraction}\label{sec:contraction}
		Before we describe the contraction $\varphi:Z\rightarrow \overline{Z}$ given above, we briefly recall the following example of a manifold of $OG10$ type with an $E_8(-2)$ type involution, due to Beckmann and Oberdieck.
	
	\begin{example}\cite[Example 7.3]{BO22}\label{example: BO}
		Let $S$ be a $K3$ surface obtained as a double cover of $\bP^2$ branched in a sextic curve, and let $g\in \Aut(S)$ be a symplectic involution fixing the hyperplane class $H\in \Pic(S)$, i.e. a Nikulin involution. 
		We take $S$ to be general with these properties, so that $\NS(S)=\langle H\rangle\oplus E_8(-2),$ where $H^2=2$ and $g$ acts as $-1$ on $E_8(-2)$ \cite[\S1.2 and Proposition~2.2]{vGS07}.
		
		Let $Z_0$ be the symplectic resolution of $M_\sigma(0,2H,0)$, where $\sigma$ is a generic $G$-fixed stability condition on $S$, and $M_\sigma(0,2H,0)$ is the singular moduli space of Gieseker semistable sheaves with Mukai vector $(0,2H,0)$. The symplectic resolution $Z_0\to M_\sigma(0,2H,0)$ can be factored as $Z_0\to \overline Z_0\to M_\sigma(0,2H,0)$, where $\overline Z_0$ is obtained by blowing up along $\Sym^2 M_\sigma(0,H,0)$. 
		Then $Z_0$ is a manifold of $OG10$ type, and the authors show that $Z_0$ admits a symplectic birational involution $\iota_0$,  defined away from 120 disjoint copies of $\bP^5$. 
		
		The map $\varphi_0:Z_0\to \overline Z_0$ contracts 120 disjoint copies of $\bP^5$, indexed by the pairs of roots of $H^2(S,\bZ)_{\langle g\rangle}\cong E_8(-2)$. The corresponding isolated singularities of $\overline{Z}_0$ are locally isomorphic to $(\overline \calO_{min}^{\fsl_6}, 0)$ \cite[Theorem~6.5]{AS}.
		
		Notice that $$\NS(Z_0)=H^0(S,\bZ)\oplus E_8(-2)\oplus H^4(S,\bZ)\oplus \langle -6\rangle\cong U\oplus E_8(-2)\oplus\langle -6\rangle.$$
		Thus we have a primitive embedding $E_8(-2)\hookrightarrow \NS(Z_0)$, and the involution $\iota_0^*$ acts on $H^2(Z_0,\bZ)$ by $g^*$ on $H^2(S,\bZ)$ and fixes the exceptional divisor. The involution descends to a regular involution $\overline\iota_0$ on $\overline Z_0$.
		
		We note also that the fixed locus $\Fix(\overline\iota_0)\subset \overline{Z}_0$ is the disjoint union of one connected component of dimension 6 with 120 isolated singularities, and 119 smooth K3 surfaces \cite[Proposition 7.1]{BO22}.
	\end{example}
	
	We return to our current situation. 
	
	\begin{proposition}\label{prop: contract 120}
		Let $Z$ be a projective manifold of $OG10$ type and let $\iota\in\Bir_S(Z)$ be an involution of Nikulin type. After replacing $Z$ by a birational model, let $\varphi:Z\to\overline Z$ be the contraction of
		Theorem~\ref{thm: contract to regular}. 
		
		Then the exceptional locus of $\varphi$ is a disjoint union of 120 Lagrangian projective spaces, i.e., $\mathrm{Exc}(\varphi)=\bigsqcup_{i=1}^{120} P_i$ with $P_i\cong \bP^5$. Each $P_i$ is contracted to a distinct isolated point $\{x_i\}\in\overline{Z}$. Further, for every $1\leq i\leq 120$, we have a local isomorphism:
		$$(\overline{Z}, x_i)\cong \overline{\calO_{min}}^{\mathfrak{sl}_6}.$$
	\end{proposition}
	
	To prove the proposition, we will deform the contraction $\varphi:Z\rightarrow \overline{Z}$ to the small contraction of Example \ref{example: BO}.
	
	\begin{proof}
		
		By Theorem~\ref{thm: contract to regular}, we have
		\[
		N:=N(Z/\overline Z)=H^2(Z,\bZ)_G\cong E_8(-2).
		\]
		Similarly, let $\varphi_0:Z_0\rightarrow \overline{Z}_0$ be the contraction of Example \ref{example: BO}. Again $N_0:=N^1(Z_0/\overline{Z}_0)\cong E_8(-2)$. The manifold $Z_0$ admits a birational involution $\iota_0$, and letting $G_0=\langle \iota_0\rangle$ we have $N_0=H^2(Z_0,\bZ)_{G_0}$.
		
		We can write the $OG10$ lattice $\Lambda$ as $\Lambda=K\oplus E_8(-1)\oplus E_8(-1)$, where $K=U^{\oplus 3}\oplus A_2(-1)$. By \cite[Theorem 3.1]{MM25}, the two lattice involutions above are conjugate to the standard involution $s(k,x,y)=(k,y,x)$ written in this basis, and their anti-invariant lattices can be identified with  
		$$N_{std}:=\{(0,x,-x)\mid x\in E_8(-1)\}\cong E_8(-2)$$ via orientation-compatible markings $\eta:H^2(Z,\bZ)\rightarrow \Lambda$, $\eta_0:H^2(Z_0,\bZ) \to \Lambda$.
		We obtain an orientation preserving isometry $m:=\eta^{-1}\circ\eta_0:H^2(Z_0,\bZ)\rightarrow H^2(Z,\bZ)$; it is thus a parallel-transport operator, and $m(N_0)=N$.
		
		By Proposition \ref{prop:BL-resolution-chamber}, we will obtain a deformation of $\varphi:Z\rightarrow \overline{Z}$ to $\varphi_0:Z_0\rightarrow \overline{Z}_0$, provided that the image of the resolution K\"ahler cone of $Z_0$ contains the K\"ahler cone of $Z$. Further, it suffices to choose the parallel-transport operator $m$ in such a way that it identifies the positive relative wall divisors - these correspond exactly to the roots of $E_8(-2)$.
		
		Choosing an ample class on $Z$ and on $Z_0$ determines positive-root systems $R\subset N$ and $R_0\subset N_0$. We can choose an element $w\in W(E_8)$ (acting as $w(k,x,y)=(k,wx,wy)$ on $\Lambda$) such that $w(m(R_0))=R$. This element commutes with the standard involution $s$, and is orientation-preserving, hence a monodromy operator. Thus replacing $m$ with $w\circ m$ gives a parallel transport operator which identifies the positive root systems. Thus we obtain a deformation of the two contractions, and in particular the deformation of the targets is locally trivial. In particular, $\overline Z$ has the same 120 isolated singularities as $\overline Z_0$. Moreover, the local trivialisations lift to the resolutions by \cite[proof of Proposition 5.2, Lemma 5.3]{AV21}.
		Hence the corresponding fibers are biholomorphic, and
		$$\mathrm{Exc}(\varphi)=\bigsqcup_{i=1}^{120} P_i, \qquad P_i\cong \bP^5.$$
		Since each $P_i$ are pairwise disjoint connected components of $\mathrm{Exc}(\varphi)$, they are contracted to $120$ distinct points $\{x_i\}$ for $i=1,\dots 120$. 
		Moreover, by Theorem \ref{thm: deform}, the involution $\overline\iota_0$ extends along this locally trivial deformation. By construction, the parallel transport operator $w\circ m$ identifies the actions of $\iota_0$ and $\iota$ on second cohomology. Thus the induced involution on $\overline Z$ is $\overline\iota$
		by Lemma \ref{faithfulness of rep - add}. Since $\overline\iota_0$ fixes each of the $120$ singular points of $\overline Z_0$, the same holds for $\overline\iota$.
		
	\end{proof}
	
	\subsection{The fixed locus}\label{sec:fixed locus}
	We can now use our locally trivial deformation of the contraction $\varphi:Z\to \overline{Z}$ to $\varphi_0: Z_0 \to \overline{Z}_0$ to obtain the following description of all the components of $\Fix(\overline\iota).$
	
	\begin{lemma}\label{lemma: fix}
		There is one six dimensional component of $\Fix(\overline{\iota})$ and 119 components that are smooth $K3$ surfaces.
		The six dimensional component $F$ intersects $\Sing(\overline{Z})$ at the 120 isolated points $\{x_i\}_{i=1}^{120}.$ 
	\end{lemma}
	\begin{proof}
		By the proof of Corollary \ref{cor: fix def}, it suffices to determine the fixed locus on $\overline Z_0$.
		On the model $\overline Z_0$, the fixed locus of $\overline\iota_0$ consists of a sixfold with 120 isolated singularities, and 119 $K3$ surfaces, disjoint from $\Sing(\overline Z_0)$ \cite[Proposition 7.1]{BO22}.
	\end{proof}

	\begin{proposition}\label{prop: local fixed sixfold}
		The six-dimensional component $F$ is a $\bQ$-factorial terminal
		symplectic variety. Its singular locus consists of the $120$ points
		$x_i\in\Sing(\overline Z)$, and for each $i$ we have a local analytic
		isomorphism
		\[
		(F,x_i)\cong(\bC^6/\{\pm\id\},0).
		\]
	\end{proposition}
	\begin{proof}
		Away from the singular locus of $\overline{Z}$, the component $F$ is smooth and symplectic. It suffices to prove the local analytic isomorphism of singularities - indeed, these singularities are isolated singularities, and are thus symplectic, $\bQ$ factorial and terminal.
		
		Fix $x=x_i$, and write $(\overline{Z}, x)\cong (\overline{\calO_{min}}^{\mathfrak{sl}_6},0).$ We will analyse the local action of $\overline{\iota}$. Recall that $\overline{\iota}$ does not lift to the chosen resolution, since it is strictly birational on $Z$. To see this, let $\ell_i\subset P_i$ be a line and let $A$ be an ample divisor on $Z$. Since the class of $\ell_i$ belongs to $N(Z/\overline Z)_{\bQ}=H^2(Z,\bQ)_G$, we have
		\[
		(\iota^*A)\cdot\ell_i=-A\cdot\ell_i<0.
		\]
		It follows that $\overline\iota$ does not lift to a regular automorphism of the chosen resolution in a neighbourhood of $x_i$.
		
		Recall that $$\overline{\calO_{min}}^{\mathfrak{sl}_6}:=\{X \in \mathrm{Mat}_6(\bC) \mid \Tr(X)=0, \rank(X)\leq1, X^2=0\},$$ and notice that the involution $\overline{\iota}$ fixes the singular point and does not lift to a regular automorphism of the chosen symplectic resolution of $\overline{\calO_{min}}^{\mathfrak{sl}_6}$. 
		Let $\overline{\iota}_0$ be the induced involution of the tangent cone of $\overline{\calO_{min}}^{\mathfrak{sl}_6}$. Since $\overline{\calO_{min}}^{\mathfrak{sl}_6}$ is already a cone, we view $\overline{\iota}_0$ as a graded symplectic involution of $\overline{\calO_{min}}^{\mathfrak{sl}_6}$.
		
		By Lemma \ref{lemma: local behaviour}, $\overline{\iota}_0$ is a outer graded symplectic automorphism of $\overline{\calO_{min}}^{\mathfrak{sl}_6}$ (see Appendix \ref{appendix: mukai flop} for more details).
		An outer automorphism is given (up to conjugacy) by  $$\overline{\iota}_0(X)=-B^{-1}X^TB,$$ where $B$ is either symmetric or skew-symmetric.
		If $B$ is symmetric, then the fixed locus is given as $$\overline{\calO_{min}}^{\mathfrak{sl}_6}\cap \mathfrak{so}_6=\{0\}.$$ Indeed, every nonzero element of $\overline{\calO_{min}}^{\mathfrak{sl}_6}$ has rank 1, while a skew-adjoint matrix has even rank.
		If $B$ is skew-symmetric, then the fixed locus of $\overline{\iota}_0$ is given as
		$$\overline{\calO_{min}}^{\mathfrak{sl}_6}\cap\mathfrak{sp}_6.$$
		Indeed, under the identification $X\mapsto BX$, the fixed locus is the cone of symmetric matrices of rank at most one, which is the affine cone over the second Veronese embedding of $\bP^5$.
		Notice that  
		$\overline{\calO_{min}}^{\mathfrak{sl}_6}\cap\mathfrak{sp}_6=\overline{\calO_{min}}^{\mathfrak{sp}_6}\cong \bC^6/\pm \id .$ 
		
		Note that each singular point $x$ is contained in the 6 dimensional component $F$ by Lemma \ref{lemma: fix}. Since $F$ is fixed pointwise by $\overline\iota$, the induced map on associated graded rings gives a closed immersion: $$C_{x}F\subset\Fix(\calO_{min}^{\fsl_6}, \overline{\iota}).$$ 
		As $F$ has dimension $6$, its tangent cone near $x$ also has dimension 6, and so the matrix $B$ above is skew-symmetric. It follows that $C_{x}F=\Fix(\calO_{min}^{\fsl_6}, \overline{\iota})\cong \bC^6/\pm \id$, since the latter is 6-dimensional and integral.
		We obtain a flat degeneration of $(F,x)$ to $(\bC^6/\pm \id,0)$ via deformation to the tangent cone. The later singularity is rigid by Schlessinger's theorem \cite[Theorem 3]{schlessinger}, and therefore the deformation is locally trivial. 
		It follows that we have a local isomorphism:
		$$(F, x)\cong (\bC^6/\pm id, 0).$$
	\end{proof}
	
	By applying Proposition \ref{prop: contract 120} and Corollary \ref{cor: fix def}, we obtain the following:
	\begin{corollary}
		The locally trivial deformation types of $F$ and $Y:=\overline{Z}/\langle \overline{\iota}\rangle$ are independent of $(Z,\iota)$.
	\end{corollary}
	
	\subsection{The case of cubic fourfolds}\label{sec:cubic case}
	Let $(X,G)$ be a very general cubic fourfold with a symplectic involution $\phi$, and let $G=\langle \phi\rangle$. 
	Let $\pi:Z\to B$ be the LSV model of Theorem \ref{thm: singular LSV}, with induced involution $\iota$.
	In this case the contraction $\varphi$ is compatible with the Lagrangian fibration, so that $\pi=\overline\pi\circ\varphi$. 
	The proof of Proposition~\ref{prop: contract 120} applies since $N(Z/\overline Z)=H^2(Z,\bZ)_G$ by Proposition \ref{prop: coho of barZ}.
	
	We follow \cite[Corollary 4.4, Theorem 4.5]{Mar23}. We choose coordinates $[x_0:\dots :x_5]$ of $\bP^5$ such that $$\phi:[x_0:\dots:x_5]\mapsto [x_0:x_1:x_2:x_3:-x_4:-x_5],$$ and the equation of $X$ is given as 
	$$\sum_{i=0}^3x_iq_i(x_4,x_5)+g(x_0,\dots x_3)=0,$$ where $g$ is a homogeneous cubic, and $q_i$ are homogeneous of degree 2.
	
	We define:
	$$L=\{x_0=x_1=x_2=x_3=0\}\cong \bP^1,\qquad \Pi:=\{x_4=x_5=0\}\cong \bP^3,$$ and note that the pointwise fixed locus $\Fix(G,X)= L\sqcup S$ where $S:=\Pi\cap X$.
	On $B:=(\bP^5)^\vee$, the fixed locus is:
	$$\Fix(G, B)=B^+\sqcup B^-,$$
	where $B^+:=L^\vee \cong \bP^3$ and $B^-\cong \Pi^\vee\cong \bP^1$, i.e. parametrising hyperplanes containing $L$ or $\Pi$ respectively. For $b=[H_b]\in B$, we write $Y_b=X\cap H_b$ for the hyperplane section. For $b\in B^\pm$, the hyperplane section $Y_b$ is invariant, and inherits an induced involution $\tau_b=\phi|_b$.
	
	We recall that an involution $\tau$ of a smooth cubic threefold $Y\subset\bP^4$ is of \emph{Eckardt type} if it fixes an isolated point (necessarily an Eckardt point) or \emph{non-Eckardt type} otherwise (see \cite[Theorem~3.5]{GAL11}). We also denote by $\tau$ the induced involution on $J(Y)$ and write $J(Y)^\tau=\ker(1-\tau)^0$.
	
	\begin{lemma}\label{lem: fixed IJ}
		Let $Y$ be a cubic threefold with involution $\tau$.
		The fixed locus of the action of $\tau$ on $J(Y)$ consists of:
		\begin{enumerate}[align=right, labelindent=0pt,
			labelwidth=9em, leftmargin=!]
			\item[(Eckardt case)] 64 translates of an elliptic curve,
			\item[(non-Eckardt case)] a single abelian threefold.
		\end{enumerate}
		The induced polarisations on $J(Y)^\tau$ are of type $(2)$ and $(1,2,2)$, respectively.
	\end{lemma}
	\begin{proof}
		The abelian subvarieties $J(Y)^\tau$ and $J(Y)^{-\tau}:=\operatorname{Im}(1-\tau)$ are
		complementary, and $J(Y)^\tau\cap J(Y)^{-\tau}$ is the
		kernel of the induced polarisation on $J(Y)^\tau$. Since
		$\Fix(\tau,J(Y))=J(Y)^\tau+J(Y)^{-\tau}[2]$, we have
		\[
		\big|\pi_0(\Fix(\tau,J(Y)))\big|=\frac{|J(Y)^{-\tau}[2]|}{|J(Y)^\tau\cap J(Y)^{-\tau}|}.
		\]
		The polarisation types and dimensions follow from \cite[Lemma~1.12]{CMZ} and
		\cite[Lemma~1.4]{CMMZ}. Thus the number of components is
		$2^8/2^2=64$ and $2^4/2^4=1$, respectively.
	\end{proof}
	Let $U^\pm\subset B^\pm$ be the open subsets parametrising smooth hyperplane sections. We have:
	\begin{lemma}\label{lem: 6.1}
		Both $U^\pm$ are non-empty. For $b\in U^+$, the involution $\tau_b:=\phi|_{Y_b}$ on $Y_b$ is a non-Eckardt involution, whereas for $b\in U^-$ the involution $\tau_b$ is an Eckardt involution.
	\end{lemma}	
	
	\begin{proof}
		A general hyperplane containing $L$ intersects the cubic $X$ smoothly away from the line. A hyperplane is singular at $x\in L$ precisely when it is the tangent hyperplane $T_xX$; these hyperplanes cut out a curve in $B^+\cong \bP^3$. Similarly, for a hyperplane $H$ containing $\Pi$, the intersection $X\cap H$ is smooth away from the cubic surface $S$. One can check directly that $T_xX$ does not contain $\Pi$ for any $x\in S$, so $U^-$ is non-empty.
		
		The eigenspaces of $\phi$ on the hyperplane $H$ have dimensions $(3,2)$ for $[H]\in B^+$ and $(4,1)$ for $[H]\in B^-$, proving the claim.
	\end{proof}
	
	We now identify $F$ more geometrically over the locus of smooth hyperplane sections, and obtain a distinguished $K3$ component of the fixed locus.
	
	\begin{lemma}\label{lem: dim of components of fixed loci}
		There is a unique component $F\subset \Fix(\overline\iota)$ of maximal dimension 6 lying over $B^+$. There is a distinguished component $\Sigma\subset\Fix(\overline\iota)$ of dimension 2 lying over $B^-$.
	\end{lemma}
	\begin{proof}
		The Lagrangian fibration $\overline \pi$ is equivariant, hence each component of $\Fix(\overline\iota)$ has image contained in either $B^+$ or $B^-$. Let us first consider $B^+$. 
		
		Let $\calY_{+}\rightarrow B^+$ be the linear subsystem of $\iota$-invariant hyperplane sections of $X$ parameterised by $B^+$. Let $b\in B^+$ be a general point. Then $b$ represents a smooth hyperplane section $Y_b\subset X$ that is invariant under the involution $\phi\in \Aut(X)$, and contains the point-wise fixed line $P^+\subset X$. One sees that the induced involution $\phi|_{Y_b}=\tau_b\in \Aut(Y_b)$ is a non-Eckardt involution, as in \cite{CMMZ}. 
		
		By Lemma \ref{lem: fixed IJ}, it follows that $\Fix(\overline{\iota})\cap \pi^{-1}(b)= \ker(1-\tau)^0$, a three dimensional abelian variety. Now consider the open subset $U^+\subset B^+$ parametrising smooth hyperplane sections, and consider $\pi^{-1}(U^+)\rightarrow U^+.$ This is an abelian scheme with a zero section, with $\overline{\iota}$ acting fiberwise. It follows that the subvarieties $J(Y_b)^{\tau_b}:=\ker(1-\tau_b)^0$ globalise to a relative abelian subscheme $F^+\rightarrow U^+$, whose closure in $\overline{Z}$ is the desired component $F\subset \Fix(\overline{\iota})$. Again by Corollary \ref{cor: norm is HSV}, the normalisation of $F$ is holomorphic symplectic. 
		
		Next we consider $B^-$. A general point $b\in B^-$ represents a smooth hyperplane section $Y_b\subset X$ that is invariant under the involution $\phi\in \Aut(X)$, but now contains the point-wise fixed cubic surface $S\subset P^-\cong \bP^3$. One sees that the induced involution $\phi|_{Y_b}=\tau_b\in \Aut(Y_b)$ is an Eckardt involution by Lemma \ref{lem: 6.1}. 
		
		It follows from Lemma \ref{lem: fixed IJ} that $\ker(1-\tau_b)^0\subset Fix(\overline{\iota})\cap \pi^{-1}(b)$, a one dimensional abelian variety, along with 63 translates. The components $J(Y_b)^{\tau_b}):=\ker(1-\tau_b)^0$ globalise as above, giving a distinguished component $\Sigma\subset \Fix(\overline{\iota})$, again a holomorphic symplectic surface.
	\end{proof}

	\begin{remark}
		In fact, 64 of the smooth $K3$ surfaces have elliptic fibrations and dominate $B^-$. The remaining $K3$ surfaces map into curves contained in the discriminant in $B^+$. We omit the proof for brevity.
	\end{remark}
	
	Theorem \ref{mainthmprym} now follows from the following theorem:
	
	\begin{theorem}\label{theorem: W1}
		There is a unique six-dimensional component $F\subset \Fix(\overline{\iota})$. The variety $F$ is an irreducible holomorphic symplectic variety, with the following properties:
		\begin{enumerate}
			\item The induced  Lagrangian fibration $\pi_F:F \rightarrow B^+\cong \bP^3$ has general fiber 
			$$J(Y_b)^{\tau_b}cong J(\widetilde{C_b})/\mu^*J(C_b),$$ where $\mu:\widetilde{C_b}\rightarrow C_b$ is a double cover of a smooth cubic curve $C_b$ branched in 6 distinct points;
			\item The smooth fibers of $\pi_F$ admit a $(1,2,2)$ polarisation;
		\end{enumerate}
	\end{theorem}
	
	\begin{proof}
		The component $F$ is unique by the previous Lemma, and is smooth away from the singular locus of $\overline{Z}$. The normalisation $F$ is a holomorphic symplectic variety by Corollary \ref{cor: norm is HSV}.
		
		By \cite[Lemma 2.1 and Theorem 2.5]{CMMZ}, for a general $b\in B^+$ we have that the invariant sub-abelian variety $J(Y_b)^\tau\subset J(Y_b)$ is isomorphic to $J(\widetilde{C}_b)/\mu^*J(C_b)\cong \Prym(\widetilde C_b/C_b)^\vee$. Here, $C_b$ is a plane cubic curve obtained as a component of the discriminant curve of the conic bundle $Bl_{P^+} Y_b\rightarrow \bP^2$, and $\mu:\widetilde{C_b}\rightarrow C_b$ is the double cover of $C_b$ branched in 6 points, corresponding to the intersection of $C_b$ and a conic. The abelian variety $J(Y_b)^{\tau_b}$ is naturally equipped with a $(1,2,2)$ polarisation. Since the general fiber $J(Y_b)^{\tau_b}$ is contained in a Lagrangian fiber of $\overline\pi,$ it is also Lagrangian in $F$. Thus $F$ has a (non-isotrivial) Lagrangian fibration with the desired properties.
		To prove that $F$ is an \textit{irreducible} holomorphic symplectic variety, we will prove that the general fiber of $\pi_F$ is a simple abelian variety and apply Proposition \ref{prop: irr sympl crit}.
		
		Let $\calM$ denote the moduli space of smooth cubic threefolds with an involution of non-Eckardt type, and $\calP:\calM\rightarrow \calA_3^{(1,2,2)}$ the corresponding period map where $\calP[(Y,\phi)]=J(Y)^\phi$.
		Let $\calM_0 \subset \calM$ be the open subset parametrising cubic threefolds satisfying the condition that when projecting from the unique fixed line, the conic component of the discriminant curve is smooth.
		By \cite[Proposition 3.4]{CMMZ}, the period map restricted to the open subset $\calM_0$ is an open embedding.
		
		A very general polarized abelian threefold is simple, thus for a very general $(Y,\tau)\in \mathcal M_0$, the invariant abelian threefold $J(Y_b)^{\tau_b}$ is simple. Let $\calI$ be the moduli space parametrising pairs $(X,H)$ where $X$ is a cubic fourfold with symplectic involution, and $H$ is an invariant hyperplane section of $X$ such that $(X\cap H, \iota|_H)$ is a cubic threefold with non-Eckardt involution. Consider the map $q:\calI\rightarrow \calM$; this map is easily seen to be dominant. 
		Thus for a very general cubic fourfold $X$ with symplectic involution, and very general hyperplane section $b\in B^+$, the variety $J(Y_b)^\tau_b$ is simple. It follows $F$ is an irreducible holomorphic symplectic variety satisfying $(1)-(2)$.
	\end{proof}
	
\begin{remark}\label{rem: Matteini}
	The double covers $\mu_b:\widetilde C_b\to C_b$ of Theorem \ref{theorem: W1} are all obtained by restricting the same double cover of $S=\Pi\cap X$, the pointwise fixed cubic surface. Indeed, $S$ is a component of the discriminant locus of the conic bundle $Bl_LX\to \Pi$, where $L$ is the pointwise fixed line. The component $S$ thus is equipped with a double cover $\widetilde S\to S$, branched in a genus 4 curve $R:=S\cap Q$ for the quadric cone $Q$. The surface $\widetilde S$ is a $K3$ surface, and parametrised lines in $X$ that are invariant under the involution $\phi$ \cite[\S7]{Cam12}. In the above coordinates,  $\widetilde S$ is given by
	\[
	\widetilde S=\left\{(p,x)\in L\times S\ \middle|\
	\sum_{i=0}^3x_iq_i(p)=0\right\}.
	\]
	The second projection gives the double cover \cite[Proposition~3.5.1]{MarThesis}. 
	For $x\in C_b=S\cap H_b$, the two roots give precisely the two lines in the conic residual
	to $L$ in $\langle L,x\rangle\cap Y_b$. Thus
	$\widetilde C_b=\widetilde S\times_S C_b$.
	
	Let $U\subset U^+$ be the open subset where the conic in the
	discriminant of the projection from $L$ is smooth. Over $U$ the
	isomorphism of \cite[Theorem~2.5]{CMMZ} holds in families. Indeed,
	the correspondence given by the lines of the conic bundle and
	the pullback to the normalisation of the discriminant double cover
	are both defined over $U$, as are their duals. Hence
	\[
	F_U\cong\mathcal P^\vee,\qquad
	\mathcal P_b=\Prym(\widetilde C_b/C_b),
	\]
	where $\mathcal P\to U$ is the relative Prym variety. This gives
	the dual fibration asked for in \cite[\S6.2]{Saw20} over $U$ for
	the special family of Matteini systems considered in
	\cite[Corollary~3.5.3]{MarThesis} (see also \cite{Mat16}).
	
	One also sees directly that $\pi_F$ is non-isotrivial. The
	$j$-invariant of the plane sections of $S$ varies, since it has
	poles at the nodal members of a general pencil. The polarised
	Prym varieties therefore vary by the Torelli theorem for these
	double covers \cite[\S3]{CMMZ}.
\end{remark}

	\subsection{The second betti number of $F$}\label{sec:second betti number}
	We retain the notation of Remark \ref{rem: Matteini}. Let $p:\widetilde C\to B^+$ be the family of curves $\widetilde C_b$, and let $\sigma$ be the covering involution of the double cover $\widetilde S\to S$. All cohomology groups in this section have $\bQ$ coefficients, we omit for ease of notation.
	
	In order to compute $b_2(F)$, we will use the Shioda--Tate formula to determine the Picard number of $F$. The description of the generic fiber of $\pi_F$ as the dual of a Prym variety allows us to relate the Mordell--Weil rank of $\pi_F$ to the Picard group of the $K3$ surface $\widetilde S$.
	
	We first show that both $\pi_F$ and $p$ have integral fibers in codimension one.
	
	\begin{lemma}\label{lem: integral pencil}
		Over a general point of any prime divisor in $B^+$, the fibers of $p:\widetilde{\mathcal C}\to B^+$ and $\pi_F:F\to B^+$ are integral.
	\end{lemma}
	\begin{proof}
		Let $\ell\subset B^+$ be a general pencil, and denote by $\mu:\widetilde{\mathcal C}_\ell\to\mathcal C_\ell$ the induced double cover. Let $\eta$ denote the generic point of $\ell$ and write
		\[P_\eta:=\Prym(\widetilde C_\eta/C_\eta).\]
		By Remark~\ref{rem: Matteini}, the generic fiber of
		$\pi_F^{-1}(\ell)\to\ell$ is isomorphic to $P_\eta^\vee$.
		There are two ways for the curve $\widetilde C_b$ can become singular - either the plane is tangent to $S$, or tangent to the discriminant curve $R$. In the first case, $C_b$ is irreducible with a node, whereas in the second it is still smooth but two ramification points collide. In both cases, $\widetilde{C}_b$ is still integral with either 2 or 1 nodes respectively. This proves the assertion for $p$.
		
		The inverse image of the pencil $\pi_F^{-1}(\ell)\subset F$ avoids $\Sing(F)$ and is smooth by Bertini, with relatively trivial canonical bundle by adjunction. It is therefore a minimal model of the compactified dual Prym. By \cite[Corollary 5]{PrymKollar}, it suffices to show that the N\'eron model of $P_\eta^\vee$ has connected semiabelian fibers. Indeed, each fiber is then reduced and contains a dense open orbit of a connected semiabelian variety, and hence is integral.
		
		The total space $\widetilde{\mathcal C}_\ell$ is the blow-up of $\widetilde S$ at the base points of the pencil.
		In particular, it is regular, and since every fiber is integral, it follows that $\Pic^0(\widetilde{\mathcal C}_\ell/\ell)$ is the N\'eron model of its generic fiber by \cite[\S9.5, Theorem 1]{BLR90}. 
		The fixed locus of $-\sigma^*$ on $\Pic^0(\widetilde\calC_\ell/\ell)$ is smooth, and its generic fiber is the Prym \cite[Proposition 2.6]{BCGPSV}. 
		It is thus the the N\'eron model of the Prym $P_\eta$.  
		
		Let $b\in \ell$ be such that $\widetilde C_b$ is nodal. We claim that the fiber $P_b=\{\calE\in \overline{J(\widetilde C_b)}\mid \sigma^*\calE\cong \calE^\vee\}$ is connected. Note that $P_b$ is an open subset of the fixed locus of the extended involution $-\sigma^*$ to the compactified Jacobian $\overline{J(C_b)}$. In both cases, the fixed locus on $\overline{J(C_b)}$ has unique irreducible component of dimension 3, namely the one containing $\calO_{\widetilde C_b}$ \cite[Lemmas 2.9-2.11]{BCGPSV}. It follows that $P_b$ is connected, and hence semiabelian. In fact, $P_b$ has toric rank at most one - the non-compact part of $\overline{J(\widetilde{C}_b)}$ has one factor $\bC^*$ for each node. In the case of two nodes, they are interchanged by the involution.
		
		Finally, applying \cite[Proposition 2.4.2 and Theorem 5.3.2(3)]{Kim26} it follows that the N\'eron model of the dual Prym $P^\vee_\eta$ also has connected semiabelian fibers, and $F_b$ is integral.
		
	\end{proof}

	\begin{lemma}\label{lem: rational homology F}
		The variety $F$ is a rational homology manifold. In particular,
		$H^k(F)\cong IH^k(F)$ and $b_k(F)=b_{12-k}(F)$.
	\end{lemma}
	
	\begin{proof}
		By Proposition~\ref{prop: local fixed sixfold}, the link of each
		singularity of $F$ is $S^{11}/\{\pm\id\}\cong\bR\bP^{11}$, a
		rational homology sphere \cite[Example~2.42]{Hatcher02}. Thus $F$
		is a rational homology manifold and the result follows from
		\cite[Theorem~6.6.3]{Maxim19} and Poincar\'e duality.
	\end{proof}
	
	\begin{proposition}
		We have $b_2(F)=17.$
	\end{proposition}
	\begin{proof}
		Let $j:F\hookrightarrow\overline Z$ denote the inclusion.
		By Lemma~\ref{H2 of contraction}, we have
		$T(Z)_{\bQ}\cong T(\overline Z)_{\bQ}$.
		Since the involution is symplectic, we have $j^*(\sigma_{\overline Z})=\sigma_F$. It follows that restriction induces an isomorphism
		\[j^*:T(\overline Z)_{\bQ}\xrightarrow{\sim}T(F)_{\bQ},\]
		as both transcendental Hodge structures are generated by their holomorphic symplectic form. Thus, by Theorem~\ref{thm:DMS},
		\[\rank T(F)=\rank T(X)=14.\]
		It remains to compute the Picard number of $F$.
		
		Note also that $\rank T(\widetilde S)=14$; indeed, we have an inclusion $\widetilde S\hookrightarrow F(X)$ where $F(X)$ is the Fano variety of lines of $X$, and the same argument applies. 
		
		Let $\eta$ denote the generic point of $B^+$, and $K=\bC(B^+)$. We apply the Shioda-Tate formula \cite[Theorem 1.1]{Oguiso09ST} to the fibration $\pi_F:F\to B^+$ to get:
		$$\rho(F)= \rho(B^+)+\rank\NS(F_\eta)+\rank \mathrm{MW}(\pi_F)+\sum(m_i-1),$$ where $m_i$ is the number of prime divisors lying over the $i$-th component of the discriminant. As in the proof of
		Theorem~\ref{theorem: W1}, a very general fiber of $\pi_F$ has Picard
		number one \cite[Proposition~3.4]{CMMZ}. Thus $\rank\,\NS(F_\eta)=1$ by specialisation.
		By equidimensionality \cite[Theorem~17]{Sch20} and Lemma~\ref{lem: integral pencil}, there is a unique prime divisor lying over each prime divisor of $B^+$, hence $\sum(m_i-1)=0$. The formula becomes:
		$$\rho(F)=2+\rank \mathrm{MW}(\pi_F).$$
		
		It remains to compute the Mordell--Weil rank of $\pi_F$.
		Recall that $\operatorname{MW}(\pi_F)=F_\eta(K)$.
		By Remark~\ref{rem: Matteini}, $F_\eta$ is the dual of $P_\eta=\Prym(\widetilde C_\eta/C_\eta)$. 
		As an abelian variety and its dual are isogenous over $K$, we have
		\[
		\rank\,\operatorname{MW}(\pi_F)=\rank\,P_\eta(K)
		\]
		(see also \cite[proof of Lemma~2.3]{Oguiso09ST}).
		
		Since the double cover $\widetilde C_\eta\to C_\eta$ is ramified, we have $P_\eta=\Fix(-\sigma^*)\subset J(\widetilde C_\eta)$ by \cite[Proposition~2.6]{BCGPSV}. As anti-invariant divisor classes necessarily have degree zero, we obtain
		\[
		P_\eta(K)_{\bQ}\cong
		\operatorname{Pic}(\widetilde C_\eta)_{\bQ}^-.
		\]
		
		Now, by \cite[Proposition~2.1(iii)--(iv)]{LU20}, the restriction map
		\[
		\operatorname{Pic}(\widetilde{\mathcal C})\rightarrow
		\operatorname{Pic}(\widetilde C_\eta)
		\]
		is surjective, with kernel generated by vertical prime divisors. By Lemma~\ref{lem: integral pencil} and equidimensionality of $p$, all such divisors are invariant under $\sigma$. Thus, taking anti-invariant parts, we obtain
		\[
		\operatorname{Pic}(\widetilde C_\eta)_{\bQ}^-
		\cong\operatorname{Pic}(\widetilde{\mathcal C})_{\bQ}^-
		\cong\NS(\widetilde S)_{\bQ}^-,
		\]
		where the last isomorphism follows from the fact that
		$\widetilde{\mathcal C}\to\widetilde S$ is a $\bP^2$-bundle,
		with invariant relative hyperplane class $p^*h$, where
		$h=c_1(\mathcal O_{B^+}(1))$.
		
		Finally, we have that $\rank T(\widetilde S) =14$, and so $\rho(\widetilde S)=8.$
		The invariant classes in $\NS(\widetilde S)_{\bQ}$ are precisely the pullbacks of classes from the cubic surface $S$, we conclude that
		\[
		\rank\,\operatorname{MW}(\pi_F)
		=\rho(\widetilde S)-\rho(S)=8-7=1.
		\]
		It follows that $\rho(F)=3$, and $b_2(F)=14+3=17.$
		\end{proof}

	For an arbitrary projective manifold $Z$ of $OG10$ type equipped with an involution of Nikulin type,  the locally trivial deformation type of $F$ is independent of the pair $(Z,\iota)$. It follows from Theorem \ref{theorem: W1} and \cite[Corollary~3.10]{BGL22} that $F$ is an irreducible symplectic variety. Moreover, since locally trivial deformations preserve the Betti numbers \cite[Proposition~5.1]{AV21}, we have $b_2(F)=17$.

	\section{Quotients and cohomology}\label{sec: cohomology}
	
	Let $Z$ be a smooth hyperk\"ahler manifold of $OG10$ type. The Betti numbers for $Z$ were computed in \cite[Theorem~A]{dCRS} (see also \cite[Corollary~3.29]{GKLR22} for their LLV interpretation), as follows:
	\[
	b_0=1,\quad b_2=24,\quad b_4=300,\quad b_6=2899,
	\quad b_8=22150,\quad b_{10}=126156.
	\]
	Further the odd Betti numbers vanish, and the remaining Betti numbers follow by Poincar\'e duality.  In particular, we have that $\chi(Z)=176904$.
	
	Now let $Z$ be a manifold of $OG10$ type, equipped with an involution of Nikulin type $G:=\langle \iota\rangle \leq \Bir_S(Z)$, i.e. $\Lambda_G=E_8(-2)$. In this section, we will prove the following:
	
	\begin{theorem}\label{thm: Nikulin orbifold}
		Let $Z$ be a manifold of $OG10$ type with an involution of Nikulin type $G\leq \Bir_S(Z)$. Let $\varphi:Z\to \overline{Z}$ be the contraction given by Theorem \ref{thm: contract to regular}.
		Then the quotient $Y:=\overline Z/G$ is a projective $\bQ$-factorial terminal irreducible symplectic variety, with $\pi_1(Y_{reg})=\bZ/2\bZ$ and the following Betti numbers:
		\[
		\begin{array}{c|rrrrrrrrrrr}
			k&0&2&4&6&8&10&12&14&16&18&20\\ \hline
			\rule{0pt}{2.8ex}
			b_k(Y) &1&16&136&1563&11366&64340&11486&1563&172&16&1.
		\end{array}
		\] and the only nonzero odd betti number is $b_5=84$. In particular, $\chi(Y)=90576.$
	\end{theorem}
	
	We will prove Theorem \ref{thm: Nikulin orbifold} by computing the invariant cohomology of $\overline Z$. In order to do so, we first have to compute the cohomology of the singular symplectic variety $\overline Z$ itself. We will do so using the LLV algebra of $Z$, along with the fact that the explicit contraction $\varphi:Z\to \overline Z$ induces an $G$-equivariant sequence of mixed Hodge structures.
	
	In Section \ref{LLV} we recall the LLV algebra, and prove that the induced action of $G$ on $H^*(Z, \bQ)$ preserves the LLV decomposition of cohomology. We extend formulas of \cite{BGGG25} to the case of birational automorphism groups, allowing us to compute invariant cohomology $H^k(Z)^G$.
	In Section \ref{coho bar Z}, we compute first the Betti numbers of $\overline Z$, and prove the sequence of mixed Hodge structures associated to the contraction $\varphi$ is $G$-equivariant. This allows us finally to prove Theorem \ref{thm: Nikulin orbifold} in Section \ref{quotient Y}.
	
	For ease of notation, we will write $H^k(Z)$ for cohomology with $\bQ$ coefficients throughout this section.
	
	\subsection{LLV algebra and induced group actions}\label{LLV}
	Let $Z$ be a manifold of $OG10$ type. 
	Recall that the Looijenga-Lunts-Verbitsky (LLV) algebra is the Lie subalgebra of $\fgl(H^*(Z))$ generated by all $\fsl_2$ Lefschetz triples $\{L_\omega, h, \Lambda_\omega\}$.
	 Here $\omega\in H^2(Z)$, and $L_\omega$ the corresponding Lefschetz operator, $\Lambda_\omega$ the dual Lefschetz operator, and $h$ the degree operator, acting on $H^k(Z)$ by $k-10$.
	Work of Verbitsky \cite{Ver90} and Looijenga-Lunts \cite{LL97} shows that $\fg\cong\fso(V)\cong\fso(4,22)$; the underlying vector space $V$ is the Mukai completion  
	$$V:=H^2(Z)\oplus U.$$
	
	By \cite[Theorem 1.2(iv)]{GKLR22} the cohomology of $Z$ decomposes as a $\fg$ module as:
	$$H^*(Z)\simeq V_{(5)}\oplus V_{(2,2)},$$ 
	where $V_{(5)}$ is the Verbitsky component (i.e. the largest irreducible submodule of $\Sym^5V)$), and $V_{(2,2)}$ is the largest irreducible submodule of $\Sym^2(\bigwedge^2 V)$. 
	
	Recall that for $G\leq \Bir(Z)$, we have the representation $$\rho:G\to \Aut_{gr-ring}(H^*(Z))$$ via Proposition \ref{prop: bir on full coho}.
	The induced action of a finite group of automorphisms preserves the LLV decomposition by \cite[Proposition 3.1]{BGGG25}; we generalise to the case of birational actions.
	
	\begin{proposition}\label{prop:OG10-LLV-action}
		Let $Z$ be a hyperk\"ahler manifold
		of $\mathrm{OG10}$-type, and let $G\leq\Bir(Z)$ be a finite
		subgroup. Then the induced action of $G$ on
		$H^*(Z,\mathbb Q)$ preserves the LLV decomposition.
	\end{proposition}
	\begin{proof}
		By \cite[Theorem~1.2(iv)]{GKLR22}, the decomposition
		of $H^*(Z,\mathbb Q)$ into irreducible
		$\mathfrak g$-representations is
		\[H^*(Z,\mathbb Q)=A\oplus B,\]
		where $A\simeq V_{(5)}$ and $B\simeq V_{(2,2)}$.
		
		We claim that $B=A^\perp$ with respect to the
		cup product.
		Indeed, let $a\in A$ and $b\in B$ be homogeneous
		classes of complementary degrees. Since $A$ is
		generated by $H^2(Z,\mathbb Q)$, the class $a$ is
		a linear combination of products of degree-two
		classes. Moreover, cup product by any class
		$\alpha\in H^2(Z,\mathbb Q)$ is an operator
		$L_\alpha$ belonging to $\mathfrak g$.
		Since $B$ is a $\mathfrak g$-submodule, it
		follows that
		\[
		a\cup b\in B\cap H^{20}(Z,\mathbb Q).
		\]
		But $H^{20}(Z,\mathbb Q)\subset A$, and hence
		$B\cap H^{20}(Z,\mathbb Q)=0$. Consequently,
		$a\cup b=0$, proving
		$B\subseteq A^\perp$. Both $B$ and $A^\perp$ have the same dimension, so this must be an equality.
		
		Now let $g\in G$, and write $\rho(g)$ for its
		induced graded ring automorphism of
		$H^*(Z,\mathbb Q)$.
		Since $\rho(g)$ preserves the grading and cup
		product, it preserves the subalgebra generated
		by $H^2(Z,\mathbb Q)$. Thus
		\[
		\rho(g)(A)=A.
		\]
		Moreover, $\rho(g)$ preserves the Poincar\'e
		pairing, since it is a monodromy operator.
		Therefore
		\[
		\rho(g)(B)
		=\rho(g)(A^\perp)
		=\rho(g)(A)^\perp
		=A^\perp=B.
		\]
		This proves that both summands are $G$-stable.
	\end{proof}
	
	Now we consider $Z$ with the symplectic involution $G=\langle \iota\rangle$ such that $H^2(Z,\bZ)_G\cong E_8(-2)$. We abuse notation and write $G=\langle \iota^*\rangle$ for the induced action on $H^*(Z)$.
	  We wish to compute the dimensions of $H^k(Z)^G$. 
	  We will follow the exposition of \cite{BGGG25}. 
	To that end, let us define an automorphism $\gamma$ of $V$ by setting
	$$\gamma|_{H^2(Z)}=\iota^*|_{H^2(Z)}, \qquad \gamma|_U=\id_U.$$
	
	We denote its natural action on $V_{(5)}, V_{(2,2)}$ by $\gamma_{(5)}, \gamma_{(2,2)}$ respectively.  We denote by $V_{(5)}^\pm, V_{(2,2)}^\pm$ the corresponding eigenspaces for the corresponding actions. 
	
	By adapting the proof of  \cite[Theorem 1.2]{BGGG25} to the birational setting, we obtain the following:
	
	\begin{proposition}\label{prop:epsilon}
		Let $Z$ be $OG10$ type with $\iota\in \Bir(Z)$ an involution. Then either
		$$\dim H^*(Z)^G =  \dim V_{(5)}^++ \dim V_{(2,2)}^+,$$
		or 
		$$\dim H^*(Z)^G =  \dim V_{(5)}^++\dim V_{(2,2)}^-.$$
	\end{proposition}
	In the proof of \cite[Theorem 1.2]{BGGG25}, the authors show that $$\iota^*|{V_{(2,2)}}= \varepsilon \gamma_{(2,2)}.$$
	Thus to compute $\dim H^k(Z)^G$, we first must compute $(V_{(5)}^+)^k,(V_{(2,2)}^+)^k$, where the $k$ denotes the intersection of $V_{(5)}$ (respectively $V_{(2,2)}$) with $H^k(Z)$. Secondly, we will determine the value of $\varepsilon$ for the case of the involution we care about. 
		
		\begin{proposition}\label{prop: square epsilon}
			We have $\iota^*|_{V_{(2,2)}}=\gamma_{(2,2)}$, i.e. $\varepsilon =1$.
		\end{proposition}
		
		\begin{proof}
			We first show that there exists $a\in \Mon(Z)$ of order four such that $\iota^*=a^2$. 
			Indeed, by \cite[Proposition 6.4]{MM25b} (see also \cite[Theorem 1.2(3)(a)]{LZ22}),  there exists an isometry $b\in O^+(\Lambda)$ of order 4, whose square has coinvariant lattice $E_8(-2)$. We may conjugate $b$ so that the action of  $b^2$ coincides with that of $\eta_*(\iota)\in O^+(\Lambda)$; this follows by the uniqueness of the $E_8(-2)$ involution \cite[Theorem 3.1]{MM25}. Thus there exists $a\in \Mon(Z)\cong \Mon^2(Z)\cong O^+(\Lambda)$ inducing the action of $b$, and the claim follows.
			
			Extend $b$ to $V$ by acting as the identity on $U$. Again, adapting the proof of \cite[Proposition 3.3]{BGGG25}, we see that it applies to $a$, and we can conclude that $a|_{V_{(2,2)}}=\pm b_{(2,2)}.$ Thus $\iota^*|_{V_{(2,2)}}=(\pm b_{(2,2)})^2=\gamma_{(2,2)}.$
		\end{proof}
		
	\begin{proposition}\label{prop:invariants}
		For $G=\langle\iota\rangle$, the dimensions of the invariant cohomology groups in degrees at most ten are
		\[
		\begin{array}{c|rrrrrr}
			k&0&2&4&6&8&10\\ \hline
			\rule{0pt}{2.8ex}
			\dim H^k(Z)^G&1&16&172&1563&11486&64340
		\end{array}
		\]
		and all odd cohomology groups vanish. The remaining dimensions follow by Poincar\'e duality.
	\end{proposition}
	
	\begin{proof}
		By Proposition \ref{prop: square epsilon}, it suffices to compute the invariants for the action of $\gamma$ on the two summands.
		Put $W= H^2(Z)=W_+\oplus W_-$, where $\dim W_+=16$ and $\dim W_-=8$. 
		For $0\le j\le5$, the Verbitsky component satisfies $V_{(5)}^{2j}\cong\Sym^jW$, and the action of $G$ is completely determined by the action of $G$ on $W$.
		A monomial is invariant under $G$ precisely when it has an even number of factors from $W_-$,
		so
		\[
		\dim (V_{(5)}^{2j})^{G}
		=\sum_{\substack{0\le\ell\le j\\ \ell\text{ even}}}
		\binom{j-\ell+15}{15}\binom{\ell+7}{7};
		\]
		this is the symmetric-power calculation in the proof of
		\cite[Theorem~1.2]{BGGG25}.
		
		For the action $\gamma_{(2,2)}$ on $V_{(2,2)}$, we use the following identity of $\fg$ modules (see for instance the proof of
		\cite[Lemma~3.4]{BGGG25}):
		\begin{equation}\label{eq:tensor}
			\Sym^2(\Lambda^2V)
			\cong\Sym^2V\oplus\Lambda^4V\oplus V_{(2,2)}.
		\end{equation}
		The proof of \cite[Lemma~3.4]{BGGG25} computes the total dimension of $V_{(2,2)}^G$. To recover the
		individual degrees, we will use the degree operator $h:H^*(Z)\to H^*(Z)$.  The element $h$ acts on $ H^k(Z)$ by multiplication by $(k-10)$. On the representation $V=\Q u_-\oplus W\oplus\Q u_+$ the element $h$ has weights $-2,\ 0,\ 2,$
		(see \cite[Equation (2.25)]{GKLR22}). 
		Thus an element of $h$-weight $w$ in $V_{(2,2)}$ belongs to cohomological degree $k=10+w$. 
		
		The $h$-weights are additive under tensor products. In particular, using subscripts to denote the weights of $h$, we have
		\[
		(\Lambda^2V)_{-2}\cong W,\qquad
		(\Lambda^2V)_0\cong\Lambda^2W\oplus\Q,\qquad
		(\Lambda^2V)_2\cong W.
		\]
		Taking weight components of Equation \eqref{eq:tensor} gives the following identities:
		\[
		\begin{array}{c|c|l}
			h\text{-weight}&k&\\ \hline
			\rule{0pt}{2.8ex}
			-4&6&\Sym^2W\cong V_{(2,2)}^6\oplus \Q\\
			-2&8&W\otimes\Lambda^2W\cong V_{(2,2)}^8\oplus \Lambda^3W\\
			0&10&\Sym^2(\Lambda^2W)\oplus\Lambda^2W\cong V_{(2,2)}^{10}\oplus\Lambda^4W.
		\end{array}
		\]
		Now we can compute the dimension of $\dim (V_{(2,2)}^6)^+$ with respect to $\gamma_{(2,2)}$. 
		For example, in $h$-weight $-4$, the subspace $\bQ$ is invariant under $\gamma$.
		Consequently, we see that:
		\[
		\dim (V_{(2,2)}^6)^+
		=\binom{17}{2}+\binom{9}{2}-1=171.
		\]
		
		Altogether, we obtain the following dimensions:
		\[
		\begin{array}{c|rrrrrr}
			k&0&2&4&6&8&10\\ \hline
			\rule{0pt}{2.8ex}
			\dim(V_{(5)}^k)^+&1&16&172&1392&9102&50160\\
			\dim(V_{(2,2)}^k)^+&0&0&0&171&2384&14180\\
		\end{array}
		\]
		Applying Proposition \ref{prop:epsilon} finishes the claim.
	\end{proof}
	
	\subsection{Cohomology of $\overline{Z}$} \label{coho bar Z}
	Let $Z$ be a projective manifold of $OG10$ type equipped with a birational involution $G=\langle \iota\rangle \leq \Bir_S(Z)$ of Nikulin type.
	We consider the contraction $\varphi:Z\to\overline Z$ of Proposition~\ref{prop: contract 120}.
	The holomorphic symplectic variety $\overline{Z}$ is of independent interest. We record some cohomological properties below. 
	\begin{theorem}\label{thm: betti numbers for barZ}
		The even Betti numbers of $\overline Z$ are given by
		\[
		\begin{array}{c|rrrrrrrrrrr}
			k & 0 & 2 & 4 & 6 & 8 & 10 & 12 & 14 & 16 & 18 & 20 \\ \hline
			\rule{0pt}{2.8ex}b_k(\overline{Z})& 1 & 16 & 264 & 2779 & 22030 & 126036
			& 22150 & 2899 & 300 & 24 & 1
		\end{array}
		\]
		and the only nonzero odd Betti numbers are
		\[
		b_3(\overline Z)=112, \qquad b_5(\overline Z)=84.
		\]
		In particular, $\chi(\overline Z)=176304$.
	\end{theorem}
	\begin{proof}
		From Theorem \ref{thm: contract to regular}, we have that $H^2(\overline{Z})=(E_8(-2))^\perp \subset H^2(Z,\bQ)$, and so $b_2(\overline Z)=16.$
		
		From Proposition \ref{prop: contract 120}, the contraction $\varphi:Z\rightarrow \overline{Z}$ consists of contracting $120$ Lagrangian $\bP^5$'s. For each such Lagrangian $P_i\cong \bP^5$ for $i=1,\dots 120$ we have the following diagram:
		\[\begin{tikzcd}
			P_i\arrow[r]\arrow[d] & Z\arrow[d]\\
			\{\text{pt}\}\arrow[r] &\overline{Z}
		\end{tikzcd}\]
		which induces a long exact sequence of mixed Hodge structures \cite[Cor-Def 5.37]{mixedhodge}:
		\begin{equation}\label{eqn: MHS}
			\dots\rightarrow H^k(\overline{Z})\rightarrow H^k(Z)\oplus \bigoplus_{i=1}^{120}H^k(\{pt\})\rightarrow \bigoplus_{i=1}^{120}H^k(P_i)\rightarrow H^{k+1}(\overline{Z})\rightarrow \dots
		\end{equation}
		The result for $b_0,b_1$ follows immediately. For $b_3$, we look at $k=2$:
		\[0\rightarrow H^2(\overline{Z})\rightarrow H^2(Z)\rightarrow \bigoplus_{i=1}^{120}H^2(P_i)\rightarrow H^{3}(\overline{Z})\rightarrow H^3(Z).\] Recall that $Z$ has no odd cohomology, and $H^{even}(P_i)\cong \bQ$. The result follows. 
		
		For all even $4\leq k\leq 10$, we have:
		\[0\rightarrow H^k(\overline{Z})\rightarrow H^k(Z)\rightarrow \bQ^{120}\rightarrow H^{k+1}(\overline{Z})\rightarrow 0,\] it follows that $b_k-b_{k+1}=b_k(Z)-120$. The result on the Euler characteristic follows (by this observation, or from the formula).

		It suffices to compute the ranks of the maps $\rho_k:H^{2k}(Z)\rightarrow \bQ^{120}$. We already have $\rank\rho_1=8$. Write $V:=E_8(-2)\otimes \bQ\subset H^2(Z,\bQ)$.
		By \cite[Proposition~5.4]{MO} and Proposition~\ref{prop: contract 120}, the Beauville--Bogomolov dual of the class of a line $l_i\subset P_i$ is $c_i r_i$, where $c_i\ne0$ and the $\{\pm r_i\}$ run through the $120$ pairs of roots of $E_8(-2)$.  Thus the restriction map $\rho_1$ is given by
		$$\rho_1(D)_i=D|_{P_i} = (D\cdot l_i)h_i= c_i q(D, r_i) h_i$$ 
		where $h_i$ is the hyperplane class of $P_i$. Note that for $D$ orthogonal to $V$ we have $D|_{P_i}=0$.
		
		Thus on products of $k$ classes in $H^2(Z)$ the map $\rho_k$ factors as:
		$$\Sym^k H^2(Z)\to \Sym^k(V^\vee)\to \bQ^{120},$$ where the first map is surjective, and the second map sends $p\mapsto (c_i^kp(r_i))_i$ in the basis $h_i^k$.		
		
		We first consider $k=3$, i.e. the map $\rho_3: H^6(Z)\rightarrow \bQ^{120}$. 
		Write $(\,\cdot\,,\,\cdot\,)=-\tfrac12 q|_V$, so that $(r_i,r_i)=2$, and let $M=((r_i,r_j))_{i,j}$. Thus we have $(r_i,r_j)\in\{0,\pm1\}$ for $i\ne j$. Evaluating the cubics $(r_i,x)^3$ on the roots therefore gives the matrix
		\[
		\big((r_i,r_j)^3\big)_{i,j}=M+6\,\mathrm{Id}.
		\]
		This is invertible, since $M$ is a Gram matrix for a positive definite form. Thus $\rho_3$ is surjective. As $\dim\Sym^3(V^\vee)=120$, evaluation on the roots is an isomorphism in degree three.
		
		It follows immediately that evaluation is injective in degree two. Indeed, if a quadric vanishes on all the roots, so does its product with any linear form. Since $H^4(Z)=\Sym^2 H^2(Z)$, we obtain $\rank\rho_2=\dim\Sym^2(V^\vee)=36$. Finally, multiplying by an ample class gives the surjectivity of $\rho_4$ and $\rho_5$, since its restriction to each $P_i$ is a nonzero multiple of $h_i$. Hence
		\[
		\begin{aligned}
			b_4&=300-36=264, & b_5&=120-36=84,\\
			b_6&=2899-120=2779, & b_7&=0,\\
			b_8&=22150-120=22030, & b_9&=0,\\
			b_{10}&=126156-120=126036, & b_{11}&=0 .
		\end{aligned}
		\]
	\end{proof}
	
	\begin{corollary}
		The singularities of the variety $\overline{Z}$ are not finite quotient singularities.
	\end{corollary}
	\begin{proof}
		Poincar\'e duality fails for $H^3(\overline{Z})$ and $H^{17}(\overline{Z})$, which is enough for the conclusion.
	\end{proof}
	
	Next, we want to compute the invariant cohomology of the action of $G$ on $H^k(\overline{Z})$. To this end, we prove the following proposition:
	
	\begin{proposition}\label{prop: MHS equivariant}
		For $1\leq k\leq 5,$ the sequence
		$$0\to H^{2k}(\overline{Z})\xrightarrow{\varphi^*} H^{2k}(Z)\xrightarrow{\rho_k}\bigoplus_{i=1}^{120}H^{2k}(P_i)\xrightarrow{\delta_k} H^{2k+1}(\overline{Z})\xrightarrow{} 0$$
		is a $G$-equivariant exact sequence of mixed Hodge structures, where $G$ acts on each $H^{2k}(P_i)$ as $(-1)^k\id.$
	\end{proposition}
	\begin{proof}
		The action of $\iota^*$ agrees with that of $\overline\iota^*$ on $U:=Z\setminus\bigcup_i P_i$. Thus, by Poincar\'e duality, the pullback $\varphi^*$ is $G$-equivariant.
			
		Let us first verify that the restriction map $\rho_k$ respects the group actions.
		We have that $(\iota^*D)|_{P_i}=-D|_{P_i}$ for every divisor $D$, and we also see $\iota^*[P_i]=-[P_i]$. 
		Indeed, $\ker\rho_5$ is $G$-invariant, and $\rho_5$ is surjective already on products of five anti-invariant
		divisor classes by the proof of Theorem~\ref{thm: betti numbers for barZ}.
		 Let $A$ be an ample divisor with $A|_{P_i}=d_ih_i$ for $d_i>0$. Let $\alpha\in\ H^{2k}(Z)$ and write
		$\alpha|_{P_i}=a_i h_i^k$ and
		$(\iota^*\alpha)|_{P_i}=b_i h_i^k$. Then intersecting $\alpha\cdot A^{5-k}\cdot P_i= a_id_i^{5-k}$. On the other hand, applying $\iota^*$ gives 
		\[
		\begin{aligned}
			\alpha\cdot A^{5-k}\cdot P_i
			&=(-1)^{5-k}(-1)b_i d_i^{5-k}
			=(-1)^k b_i d_i^{5-k}.
		\end{aligned}
		\]
		As $d_i\ne0$, this gives $b_i=(-1)^k a_i$; thus the restriction maps are also equivariant.
	
		For the boundary maps, we only need to consider the maps $\delta_1$ and $\delta_2$, since the only odd cohomology groups of $\overline{Z}$ that are nonzero are $H^3(\overline{Z})$ and $H^5(\overline{Z})$ by Proposition \ref{thm: betti numbers for barZ}. Thus to check equivariance, we first compute $\delta_1(h_i)$ and $\delta_2(h_i^2)$.
		
		We need to prove $$\overline\iota^*\delta_k(h_i^k)=(-1)\delta_k(h_i^k).$$ 
		Let $P:=\sqcup_{i=1}^{120}P_i$, and $S:=\sqcup \{x_i\};$ we identify $U:=\overline{Z}\setminus S\cong Z\setminus P$.
		The map $\delta_k$ is the composite
		$$H^{2k}(P)\overset{\partial_{2k}}{\to}H^{2k+1}(Z,P)\overset{(\varphi^*)^{-1})}{\cong} H^{2k+1}(\overline{Z},S)\cong H^{2k+1}(\overline{Z}),$$ where $\partial_{2k}:H^{2k}(P)\to H^{2k+1}(Z,P)$ is the connecting homomorphism for the long exact sequence of the pair $(Z,P).$
		Let $e_i\in H^0(P)$ be the class with $i^{th}$ component 1 and 0 otherwise.  Since $H^1(\overline Z)=0$, the long exact sequence of the pair
		$(\overline Z,S)$ gives a surjection
		\[
		H^0(S)\longrightarrow H_c^1(U).
		\]
		We know that $\overline\iota$ fixes each point of $S$, and thus acts trivially on $H_c^1(U)$.
		In particular, $\overline\iota^*\partial_0(e_i)=\partial_0(e_i)$.
		
		Since the connecting maps are compatible with cup products, we see that
		$$d_i^k\delta_k(h_i^k)=\partial_{2k}(e_i\cup A^k|_P)=\partial_0(e_i)\cup(A|_U)^k.$$
		Applying $\overline\iota^*$, we see that:
		\begin{align*} 
			d_i^k\overline\iota^*\delta_k(h_i^k)&=\overline\iota^*\partial_0(e_i)\cup((\iota^*A)|_U)^k\\
			&= \partial_0(e_i)\cup((\iota^*A)|_U)^k\\
			&= \partial_{2k}(e_i\cup(\iota^*A)^k|_P)=(-1)^kd_i^k\delta_k(h_i^k),
			\end{align*}
		proving the claim.
	\end{proof}
	
		\begin{proposition}\label{prop: inv coho of barZ}
	The nonzero even invariant dimensions of $H^k(\overline{Z})^G$ are
	\[
	\begin{array}{c|rrrrrrrrrrr}
		k&0&2&4&6&8&10&12&14&16&18&20\\ \hline
		\dim H^k(\overline Z)^G&1&16&136&1563&11366&64340&11486&1563&172&16&1
	\end{array}.
	\]
	
	The only nonzero odd invariant group is $H^5(\overline{Z})^G$ with $\dim  H^5(\overline Z)^G=84$.
	In particular,
	\[
	\sum_k(-1)^k\dim H^k(\overline Z)^G=90576.
	\]
	\end{proposition}
	\begin{proof}
		We take invariant cohomology of the $G$-equivariant sequence of Proposition \ref{prop: MHS equivariant}.
		
		For odd $k$, we see that $H^{2k}(P_i)^\iota=0$. Hence for $k=1,3,5$ we have $H^{2k}(\overline{Z})^G\cong H^{2k}(Z)^G$ and $H^{2k+1}(\overline{Z})^G=0$.
		
		For $k=2$, the image of the invariant restriction map $\rho_2^\iota$ equals the image of $\rho_2$. Thus $\dim \im \rho_2^\iota= 36$.
		For $k=4$ the restriction map is surjective of rank $120$, thus $\dim \im\rho_4^\iota= 120$. Exactness identifies their kernels with $H^4(\overline Z)^\iota$ and
		$H^8(\overline Z)^\iota$, respectively, and gives
		\[
		\dim H^5(\overline Z)^\iota = \dim \operatorname{coker}\rho_2^G
		=84.
		\]
		
		For $k\ge12$, pullback identifies $ H^k(\overline Z)$ with $ H^k(Z)$
		equivariantly, and the claim follows.
	\end{proof}
	
	\subsection{The quotient $Y$}\label{quotient Y}
	
	Now we let $Y:=\overline{Z}/G$ with quotient map $q:\overline Z\to Y$. We immediately obtain the following corollary:
		
	\begin{corollary}
		The even Betti numbers of $Y$ are as follows:
		\[
		\begin{array}{c|rrrrrrrrrrr}
			k&0&2&4&6&8&10&12&14&16&18&20\\ \hline
			b_k(Y) &1&16&136&1563&11366&64340&11486&1563&172&16&1.
		\end{array},
		\] and the only nonzero odd betti number is $b_5=84$. In particular, $\chi(Y)=90576.$
	\end{corollary}
	
	\begin{proof}[Proof of Theorem \ref{thm: Nikulin orbifold}]
		The quotient $Y$ is symplectic by construction. Since $\Sing(\overline Z)$ is contained in the fixed locus, which has codimension four, we see that $\codim \Sing(Y)\geq 4$, and $Y$ is terminal \cite[Theorem 3.4]{BakkerLehn22}.
		To see that $Y$ is $\bQ$-factorial, let $D$ be a Weil divisor on $Y$. Let $\widetilde{D}$ be the strict transform of $q^*D$ on the smooth manifold $Z$. Clearly $\widetilde D$ is $G$-invariant, hence belongs to $\varphi^*H^2(\overline Z,\bQ)$. Since $\overline Z$ has rational singularities, $H^2(\overline Z,\calO_{\overline Z})\to H^2(Z,\calO_Z)$ is an isomorphism. It follows via the exponential sequence that some multiple of $\widetilde D$ is linearly eqivalent to the pullback of a Cartier divisor on $\overline Z$. Since $\varphi$ is small, it follows that $q^*D$ is $\bQ$ Cartier. It follows that $D$ is $\bQ$-Cartier.
		
		It remains to compute $\pi_1(Y_{reg}).$ Note that $\overline Z \setminus \Fix(\overline\iota)$ is isomorphic to the complement of a closed subset of codimension at least two in $Z$, hence is simply connected. The quotient is exactly $Y_{reg}$ - indeed, the quotient map is \'etale away from $\Fix(\overline \iota)$, hence \'etale over $Y_{reg}$. Thus $\pi_1(Y_{reg})=\bZ/2\bZ)$, and $H^1(Y,\calO_Y)=H^1(\overline Z, \calO_{\overline Z})^G=0$. Since the only connected normal quasi-\'etale covers of $Y$ are $\overline{Z}$ and itself, it follows that $Y$ is irreducible symplectic.

	\end{proof}
	
	We can now complete the proof of Theorem \ref{mainthmA}, and compute the Euler characteristic of $F$, the unique component of $\Fix(\overline{\iota})\subset \overline{Z}$ of dimension $6$. 
	
	\begin{corollary}
		We have $\chi(F)=1992$.
	\end{corollary}
	\begin{proof}
		The quotient map $q:\overline Z\to Y$ is two-to-one away from $\Fix(\overline\iota)$ and one-to-one on $\Fix(\overline\iota)$.
		Thus, by additivity of the Euler characteristic,
		\[
		2\chi(Y)=\chi(\overline Z)+\chi(\Fix(\overline\iota)).
		\]
		By Lemma~\ref{lemma: fix}, $\Fix(\overline\iota)$ is the disjoint union of $F$ and $119$ smooth $K3$ surfaces. Hence, by Theorems~\ref{thm: Nikulin orbifold} and~\ref{thm: betti numbers for barZ}, $\chi(F)=2\cdot 90576-176304-119\cdot 24=1992.$
	\end{proof}

	\newpage
	\appendix
	\section{The Mukai flop}\label{appendix: mukai flop}
	
	Let $V$ be a six dimensional complex vector space and consider the minimal nilpotent orbit closure in $\mathfrak{sl}(V)$: $$\overline{\calO_{min}}^{\mathfrak{sl}_6}:=\{X \in \mathfrak{sl}(V) \mid \Tr(X)=0, \rank(X)\leq1, X^2=0\}.$$
	This is a 10 dimensional isolated symplectic singularity.
	
	Every $X\in \overline{\calO_{min}}^{\mathfrak{sl}_6}$ can be written as $X=v\otimes \alpha$ for $v\in V, \alpha\in V^\vee$, and $\alpha(v)=0$.
	Classically, there are two symplectic resolutions:
	$\pi_+:T^*\bP(V)\rightarrow \overline{\calO_{min}}^{\mathfrak{sl}_6}$ and $\pi_-:T^*\bP(V^\vee)\rightarrow \overline{\calO_{min}}^{\mathfrak{sl}_6},$
	where $$T^*\bP(V):=\{(X,L):Im(X)\subset L\subset \ker(X), \dim L=1\} ,$$
	$$T^*(\bP(V^\vee):=\{(X,H): Im(X)\subset H\subset \ker(X), \dim H=5\}.$$
	Note that for $X\neq 0$, $L=\mathrm{Im}(X), H=\ker(X)$. These two resolutions are related by the standard Mukai flop \cite[Section 7.5]{FuSurvey}.
	
	We first recall the group of graded automorphisms of $\overline{\calO_{min}}^{\mathfrak{sl}_6}$. Note that $\overline{\calO_{min}}^{\mathfrak{sl}_6}$ is the affine cone over
	$$\bP(\overline{\calO_{min}}^{\mathfrak{sl}_6}):=\{(L,H)\in \bP(V)\times \bP(V^*) \mid L\subset H\}$$ embedded via the line bundle $\calO(1,1)$.
	Hence
	\[
	\Aut_{\mathrm{gr}}(\overline{\calO_{min}}^{\mathfrak{sl}_6})
	\cong
	\bC^*\times \Aut(\bP(\overline{\calO_{min}}^{\mathfrak{sl}_6}))
	\cong
	\bC^*\times\big(\PGL(V)\rtimes \bZ/2\bZ\big).
	\]
	Here \(PGL(V)\) acts on $\bP(\overline{\calO_{min}}^{\mathfrak{sl}_6})$ by
	\[
	(L,H)\longmapsto (gL,gH),
	\]
	and the nontrivial element of \(\bZ/2\bZ\) exchanges the two projections
	\[
	\bP(\overline{\calO_{min}}^{\mathfrak{sl}_6})\to \bP(V),
	\qquad
	\bP(\overline{\calO_{min}}^{\mathfrak{sl}_6})\to \bP(V^\vee).
	\]
	
	The scalar \(\bC^*\)-factor acts by dilations on the cone and rescales the symplectic form (given by the Kostant--Kirillov symplectic form). Therefore
	\[
	\Aut_{\mathrm{gr,symp}}(\overline{\calO_{min}}^{\mathfrak{sl}_6})
	\cong
	\PGL(V)\rtimes \bZ/2\bZ
	\cong
	\Aut(\mathfrak{sl}(V)).
	\]
	We call an element of $\PGL(V)$ \emph{inner}, and an element in the nontrivial
	coset of $\PGL(V)\rtimes \bZ/2\bZ$ \emph{outer}.
	Equivalently, a graded symplectic automorphism is inner if its projectivisation
	preserves the two projections of $\bP(\overline{\calO_{min}}^{\mathfrak{sl}_6})$, and outer if it exchanges them.
	
	\begin{lemma}\label{lemma: local behaviour}
		Let $\overline{\calO}:= \overline{\calO_{min}}^{\mathfrak{sl}_6}$, and let $\sigma:(\overline{\calO},0)\rightarrow (\overline{\calO},0)$ be an involution fixing $0$ and preserving a holomorphic symplectic form on the smooth locus of $\overline{\calO}$.
		 Let $\sigma_0$ be the induced automorphism of the tangent cone of $\overline{\calO}$.
		
		If $\sigma$ does not lift to an automorphism of a chosen symplectic resolution $T^*\bP(V)\rightarrow \overline{\calO}$, then $\sigma_0$ is an outer automorphism.
	\end{lemma}
	\begin{proof}
		Let $\widehat{\overline{\calO}}=Bl_0\overline{\calO}$; the exceptional divisor $$E\cong \bP(\overline{\calO})\cong\{(L,H)\mid L\subset H\subset V, \dim L =1, \dim H=5\}\subset \bP(V)\times \bP(V^\vee)$$ is the incidence variety. Since $\sigma$ fixed $0,$ it lifts to an automorphism $\hat{\sigma}\in \Aut(\widehat{\overline{\calO}})$ which restricts to $\hat{\sigma}|_E=\bP(\sigma_0)$. The exceptional divisor has two projections $E\rightarrow \bP(V)$ and $E\rightarrow \bP(V^\vee)$, which are necessarily switched by $\hat{\sigma}$. Indeed, $E$ has exactly two extremal contraction, and so every automorphism of $E$ permutes them. If $\hat{\sigma}$ preserved the first projection, then $\hat{\sigma}$ would descend to an involution of $T^*\bP(V)$, yielding a lift of $\sigma$, a contradiction. Since $\sigma$ is a symplectic automorphism, the induced automorphism $\sigma_0$ of the tangent cone of $\overline{\calO}$ is necessarily a graded symplectic automorphism of the tangent cone. It follows that $\sigma_0$ is outer.
	\end{proof}
	
	\bibliography{OG10invo}

\end{document}